%% file: main.tex
\documentclass[12pt]{article}
\usepackage[T1]{fontenc}
\usepackage[utf8]{inputenc}
\usepackage{lmodern}
\usepackage{fullpage}
\usepackage{amsmath,amssymb,amsthm}
\usepackage{enumitem,booktabs,microtype}
\usepackage{algorithm}
\usepackage[noend]{algpseudocode}
\algrenewcommand\alglinenumber[1]{\scriptsize\textcolor{black!65}{#1}}
\algnewcommand\CheckThat{\State \textbf{check} }
\newenvironment{pseudocode}
  {\small\vspace{.2em}\begin{algorithmic}[1]}
  {\end{algorithmic}\vspace{.15em}}
\usepackage{tikz,tikz-cd}
\usetikzlibrary{arrows.meta,positioning,fit,backgrounds,calc}
\usepackage[colorlinks=true,linkcolor=blue!45!black,citecolor=blue!45!black,
  urlcolor=blue!45!black]{hyperref}
\hypersetup{pdftitle={Exchange polytopes of rank three Laurent phenomenon algebras},
  pdfauthor={Oliver Daisey}}

\newtheorem{thm}{Theorem}[section]
\newtheorem{lem}[thm]{Lemma}
\newtheorem{prop}[thm]{Proposition}
\newtheorem{cor}[thm]{Corollary}
\theoremstyle{definition}
\newtheorem{defn}[thm]{Definition}
\newtheorem{example}[thm]{Example}
\newtheorem{remark}[thm]{Remark}
\numberwithin{equation}{section}
\DeclareMathOperator{\Frac}{Frac}
\DeclareMathOperator{\pol}{pol}
\newcommand{\A}{\mathcal A}
\newcommand{\F}{\mathcal F}
\newcommand{\Lr}{\mathcal L}
\newcommand{\Z}{\mathbb Z}
\newcommand{\Q}{\mathbb Q}
\newcommand{\hf}[1]{\widehat{f^{#1}}}
\newcommand{\doi}[1]{\href{https://doi.org/#1}{doi:\nolinkurl{#1}}}
\setlist[enumerate]{itemsep=0.2em,topsep=0.3em}
\setlist[itemize]{itemsep=0.2em,topsep=0.3em}

\DeclareMathOperator{\Newt}{Newt}
\newcommand{\R}{\mathbb R}
\newcommand{\Cplx}{\mathcal C}
\newcommand{\ord}{\operatorname{ord}}
\DisableLigatures{encoding = T1, family = lmtt}

\begin{document}
\begin{center}
  {\Large Exchange polytopes of rank three\\[1mm]
  Laurent phenomenon algebras}\\[5mm]
  {\small Oliver Daisey}\\[1mm]
  {\small\href{mailto:oliverjdaisey@gmail.com}{\texttt{oliverjdaisey@gmail.com}}}
\end{center}

\begin{abstract}
We classify the exchange polytopes of finite type Laurent phenomenon
algebras of rank three over unique factorisation domains of
characteristic zero. We prove that every such algebra admits an
exchange polytope by showing that its cluster complex is a triangulated
two-sphere. We then show that there are exactly $254$ combinatorial types,
of which $251$ are realised over $\Q$. The sharp upper bound on the
number of clusters is $90$.
\end{abstract}

\begingroup
\small
\setlength{\parskip}{0pt}
\tableofcontents
\endgroup
\clearpage
\input{sections/01-introduction}
\input{sections/02-preliminaries}
\input{sections/03-sphere}

\input{sections/04-boundary}
\input{sections/05-polygons}
\input{sections/06-cycles}
\input{sections/07-count}
\input{sections/08-realisation}
\input{sections/09-classification}
\input{sections/10-further-directions}

\section*{Acknowledgements}
\addcontentsline{toc}{section}{Acknowledgements}
The author would like to thank Anna Felikson for useful discussions related to the contents of this paper.

\appendix
\input{sections/a-computation}
\clearpage
\input{sections/b-catalogue}
\clearpage
\phantomsection
\addcontentsline{toc}{section}{References}
\bibliographystyle{alpha}
\bibliography{references}
\end{document}

%% file: sections/01-introduction.tex
\section{Introduction}\label{sec:intro}
Lam and Pylyavskyy introduced Laurent phenomenon algebras (LP algebras)
in \cite{lam2012laurent} as a generalisation of Fomin and Zelevinsky's
cluster algebras \cite{fomin2002cluster}. In both settings mutation replaces
one member of a cluster at a time. In an LP algebra, the ordinary exchange
polynomial may be any irreducible polynomial satisfying the seed axioms.
Consequently, there is considerable freedom even in small rank.

For cluster algebras, the finite type classification is given by Dynkin
diagrams \cite{fomin2002cluster2}. In rank two Lam and Pylyavskyy
classify finite type LP algebras by a condition on two degrees
\cite[Theorem~6.4]{lam2012laurent}. Their exchange graphs are polygons
with $3$, $4$, $5$, $6$, or $8$ sides. In rank three, the natural question is:
Which polyhedra can be obtained by fitting these polygons together?
Already in 2012 Lam reported more than twenty examples
\cite[pp.~22--23]{lamtalk}.

For linear LP algebras, Lam and Pylyavskyy conjectured finite type
and polytopality of the cluster complex
\cite[Conjectures~7.5 and~7.6]{lam2016linear}. The first conjecture
was proved in \cite{daisey}. Here we assume finite type and impose
no linearity condition. In rank three, we prove directly from the
rank two cycles that the cluster complex is a triangulated sphere
(Theorem~\ref{thm:sphere}). In particular, we obtain the pseudomanifold
and link conditions of Fomin and Zelevinsky \cite[Section~2]{fomin2002cluster2}
without assuming an underlying root system or a classification in rank
three. By Steinitz's theorem, the cluster complex is
therefore the boundary complex of a simplicial three-polytope.
Taking the dual gives a simple three-polytope.
Our main question is about which combinatorial types occur.

We identify cluster variables which differ by a coefficient unit. The \emph{exchange polytope} is the combinatorial type of the simple
polytope whose vertices correspond to clusters and whose facets
correspond to cluster variables, with incidence given by membership.
We call an exchange polynomial \emph{constant} if it involves no
cluster variable.

\begin{thm}\label{thm:main}
Let $A$ range over unique factorisation domains of characteristic zero.
The exchange polytopes of finite type LP algebras of rank three have
the following classification.
\begin{enumerate}
\item With all exchange polynomials nonconstant, there are precisely
$251$ combinatorial types. Each is realised over $\Q$.
\item Allowing constant exchange polynomials gives precisely $254$ types.
The three additional types are the tetrahedron, the triangular prism,
and the cube.
\item The number of clusters is at most $90$, and this bound is attained.
\end{enumerate}
\end{thm}

The counts in (1) and (2) are taken over the indicated coefficient rings.
This is an important distinction since, for example, an irreducible univariate polynomial over $\Q$ may become
reducible after a field extension. Table~\ref{tab:distribution} gives the
numbers by size. For each type, the
\mbox{\href{https://github.com/oliverdaisey/RankThreeLPAClassification}{GitHub repository}}~\cite{rankthreecode}
gives the vertex--facet incidences and a seed realising it.
The \href{https://oliverdaisey.github.io/code/}{interactive catalogue} shows all $254$ types in three dimensions.

In Section~\ref{sec:preliminaries}, we review seed mutation,
normalisation, and rank two cycles. In Section~\ref{sec:sphere}, we use
these cycles to prove the existence of the exchange polytope.

In Section~\ref{sec:boundary}, we treat patterns containing a seed whose
dependency graph is not strongly connected. For the remaining patterns,
the proof consists of two finite calculations. In the first, we bound
the Newton polygons of the exchange polynomials and derive necessary
conditions on how they can change under mutation. In the second, we
start with explicit seeds and determine their cluster complexes.

In Section~\ref{sec:polygons}, we record the Newton polygons and Laurent
normalisation exponents of a seed as its \emph{state}. Our bounds leave
only finitely many possible states. In Section~\ref{sec:cycles}, we also
record the three rank two cycles through each cluster and show that
these data determine a unique successor in each mutation direction.
The resulting states fall into components under mutation and relabelling.
In Section~\ref{sec:count}, we use Euler's formula to determine the
number of clusters for each component. This leaves $559$ possible
components, each of which determines the cluster complex up to isomorphism.

In Section~\ref{sec:realisation}, we verify that the mutation classes of
the explicit seeds close, independently of the first calculation.
We then recover the states from their clusters and show that all $559$
components occur (Proposition~\ref{prop:witness}). Comparing the incidence
graphs of the resulting cluster complexes gives $245$ distinct
combinatorial types.

In Section~\ref{sec:classification}, we combine these results with those
of Section~\ref{sec:boundary} to prove Theorem~\ref{thm:main} and
deduce a test for finite type. In Section~\ref{sec:further}, we discuss
extensions to higher rank.

We carry out both calculations in SageMath \cite{sagemath}.
Appendix~\ref{sec:computation} summarises the computational checks,
and Appendix~\ref{sec:catalogue} shows all $254$ types.

%% file: sections/02-preliminaries.tex
\section{Preliminaries}\label{sec:preliminaries}
We recall the definitions from \cite{lam2012laurent}. Let $A$ be a unique factorisation domain of
characteristic zero, let $K=\Frac(A)$, and put $\F=K(x_1,x_2,x_3)$.
We say that $g,h\in\F$ are \emph{associated} and write $g\sim_A h$
if $g=uh$ for some $u\in A^\times$.

\subsection{Seeds and mutation}
A \emph{seed} $S=(\mathbf x,\mathbf f)$ consists of three pairs
$(x_i,f^i)$. We label the pairs to record mutations, regarding the
collection of pairs as unordered. The \emph{cluster}
$\mathbf x=\{x_1,x_2,x_3\}$ consists of algebraically independent
generators of $\F$ over $K$. The \emph{exchange polynomials}
$f^1,f^2,f^3\in A[\mathbf x]$ satisfy the following axioms.
\begin{enumerate}[label=(LP\arabic*)]
\item Each $f^i$ is irreducible and is not divisible by a cluster variable.
\item The polynomial $f^i$ does not involve $x_i$.
\end{enumerate}
In particular, irreducible elements are nonunits. Write
$\Lr(S)=A[x_1^{\pm1},x_2^{\pm1},x_3^{\pm1}]$. The \emph{exchange Laurent
polynomial} is
\begin{equation}\label{eq:hat}
 \hf i=f^i\prod_{j\ne i}x_j^{-e_{ij}}.
\end{equation}
Here $e_{ij}$ is the largest power of $f^j$ dividing
$f^i|_{x_j\leftarrow f^j/\xi}$ in the Laurent ring with $x_j$ replaced
by a fresh variable $\xi$. For $f^i=\sum_p b_p x_j^p$ this says
\begin{equation}\label{eq:order}
 e_{ij}=\min_{p:b_p\ne0}\bigl(p+\ord_{f^j}(b_p)\bigr).
\end{equation}
Here $\ord_{f^j}(b_p)$ is the multiplicity of $f^j$ in $b_p$.
To see the formula, observe that after substitution the coefficient
of $\xi^{-p}$ is $b_p(f^j)^p$. Divisibility can therefore be tested
separately at each $p$.
By (LP1), localisation at coordinate variables does not invert $f^j$.
If $e_{ij}>0$, then $f^j$ divides $b_0$. Since $b_0$ is nonzero by
(LP1) and independent of $x_i$ by (LP2), $f^j$ is independent of
$x_i$ as well.

For a nonzero Laurent polynomial $G$ in a cluster $\mathbf q$, let
$\pol_{\mathbf q}(G)$ denote the result of multiplying $G$ by the
coordinate monomial which makes the minimum exponent in each
coordinate zero. Mutation $\mu_i$ at $i$ replaces $x_i$ by its mutation partner
$y_i$, where
\[
 x_i y_i=\hf i.
\]
Write $S_i=(\mathbf y_i,\mathbf f_i)$ for the new seed. We take
$f_i^i=f^i$. If $j\ne i$ and $f^j$ is independent of $x_i$, take
$f_i^j\sim_A f^j$. Otherwise put
\begin{equation}\label{eq:sub}
 Z=\hf i\big|_{x_j\leftarrow0},\qquad
 G=f^j\big|_{x_i\leftarrow Z/y_i}.
\end{equation}
The preceding observation gives $e_{ij}=0$, so $Z$ is defined and
nonzero. Remove from $G$ every occurrence of every prime factor of $Z$
in the new Laurent ring. Apply $\pol_{\mathbf y_i}$ to the result to
obtain $f_i^j$ up to a coefficient unit. In particular, a single division
by $\gcd(G,Z)$ may be insufficient. Write $S_{s_1\cdots s_r}$ for the
result of successive mutations at $s_1,\ldots,s_r$ in that order.

A \emph{mutation pattern} is a connected collection of seeds closed under
mutation, with the choices of coefficient units specified. The LP
algebra $\A(S)$ is the $A$-subalgebra of $\F$ generated by all cluster
variables of the pattern containing $S$. We regard the pattern as
part of the data.

Two seeds are \emph{equivalent} if, after matching their pairs, corresponding
variables and exchange polynomials are associated over $A$ as elements of $\F$.
The next lemma summarises \cite[Lemmas~2.11 and~2.13,
Propositions~2.15 and~2.16, Lemma~3.1, and
Theorem~5.1]{lam2012laurent}.

\begin{lem}\label{lem:mutationproperties}
Let $S$ be a seed in a mutation pattern and let $i\in\{1,2,3\}$.
\begin{enumerate}[nosep]
\item The mutation $S_i$ is a seed.
\item Mutating twice at $i$ returns $S$ up to coefficient units.
\item The exchange Laurent polynomial at $i$ is unchanged, so
$\widehat{f_i^i}=\hf i$.
\item If $S$ and $T$ are equivalent with matching labels, then $S_i$
and $T_i$ are equivalent.
\item \textup{(Laurent phenomenon)} Every cluster variable in the
pattern lies in $\Lr(S)$.
\end{enumerate}
\end{lem}

\subsection{Normalisation}
A \emph{normalisation} is a connected, mutation-closed pattern with
exactly one representative of each seed-equivalence class of the
original pattern. An LP algebra $\A(S)$ is of finite type if it admits a finite
normalisation. We recall why one can work with cluster classes.

\begin{lem}\label{lem:rigid}
Within a mutation pattern, the cluster up to association determines
the seed up to equivalence.
Finitely many cluster classes suffice for finite type.
\end{lem}
\begin{proof}
This is the rigidity argument of \cite[Theorem~3.1]{du2022some}
and the representative construction of \cite[Section~5]{daisey}.
Rescale and reorder the two clusters so that their coordinates agree.
Let $f$ and $g$ be their exchange polynomials at the same coordinate
$x_i$. Write the corresponding mutation partners as $u$ and $v$.
The exchange relations give
\[
 v=u\,M\frac{g}{f},
\]
where $M$ is a Laurent monomial in the retained variables times a
coefficient unit. Both $u$ and $M$ are units in the Laurent ring of
the cluster containing $u$. The Laurent phenomenon puts $v$ in this
ring, so $f$ divides $g$ there. Neither polynomial involves $u$ or
has a coordinate factor. Thus $f$ divides $g$ in the polynomial
ring. Interchanging the two seeds proves $f\sim_A g$.

Choose a single representative of each variable class. At a cluster
$\mathbf q$ of such representatives, let $u\in\mathbf q$ have chosen
partner $v$. Use $\pol_{\mathbf q}(uv)$ as its exchange polynomial.
After rescaling the coordinates, this differs from the original
exchange polynomial only by a coefficient unit. Formula~\eqref{eq:order} is unchanged by
these rescalings, so its exchange Laurent polynomial is exactly $uv$.
The polynomial representative of $uv$ is identical at the two ends of
the edge, as neither $u$ nor $v$ occurs in it. The other exchange polynomials may
be chosen up to coefficient units. Thus these representatives give a normalisation.
\end{proof}

\subsection{Rank two cycles}
Set $d_{ij}=\deg_{x_j}f^i$. For distinct $i,j,k$ let $\ell_k$ be
the period, when finite, of alternating mutation at $i,j$ with $x_k$
fixed. We count steps until the unordered cluster first returns up to
association. By a finite pattern, we mean one with finitely many seed
classes. As we show below, in a finite pattern we have
$\ell_k\in\{3,4,5,6,8\}$. We work on these classes throughout.

\begin{lem}\label{lem:cycles}
At every seed in a finite pattern, we have $d_{ij}d_{ji}<4$.
Whenever $d_{ij}d_{ji}<4$, the period $\ell_k$ is given by the following table:
\[
\begin{array}{c|ccccc}
 d_{ij}d_{ji} &0,\ f^i\sim_A f^j &0,\ f^i\not\sim_A f^j &1&2&3\\ \hline
 \ell_k&3&4&5&6&8 .
\end{array}
\]
On return, the moving labels are interchanged if and only if $\ell_k$ is odd.
\end{lem}
\begin{proof}
Put $B=A[x_k^{\pm1}]$. Freezing $x_k$ replaces the two moving
exchange polynomials $f^r$ by $x_k^{-e_{rk}}f^r$ over $B$, and this
commutes with both moving mutations
\cite[Proposition~3.7]{lam2012laurent}. These factors are units in
$B$. The degrees in the moving variables are unchanged. Moreover,
$f^i\sim_B f^j$ implies $f^i\sim_A f^j$, since both have minimum
$x_k$-exponent zero and $B^\times=A^\times x_k^\Z$.
A finite pattern gives only finitely many frozen classes along this
walk. The rank two classification \cite[Proposition~6.3 and
Theorems~6.4 and~6.6]{lam2012laurent} therefore gives the degree
bound. Whenever the product is below four it gives the indicated
period over $B$.

It remains to check that freezing does not shorten the period.
Suppose two moving variables $u,v$ in clusters containing $x_k$
satisfy $v=\epsilon x_k^a u$ with $\epsilon\in A^\times$ and $a\in\Z$.
In a cluster containing $u$, mutate $x_k$ to $y_k$. If $a=-b<0$,
then $v=\epsilon u y_k^b/(\hf k)^b$. The numerator is a Laurent unit
in the new cluster, whereas $\hf k$ is a nonunit by (LP1). This
contradicts the Laurent phenomenon. Interchanging $u$ and $v$ excludes
$a>0$. Thus $a=0$, and Lemma~\ref{lem:rigid} gives the return of the
whole seed.

Write the successive moving pairs as $\{u_r,u_{r+1}\}$, replacing
$u_r$ by $u_{r+2}$. On the first return after $f$ steps one has
$u_f\sim_A u_0$ and $u_{f+1}\sim_A u_1$. Indeed the returning edge
of the polygon differs from the outgoing edge, so it retains the
other initial variable. The slot of $u_r$ alternates with $r$, which
proves the permutation assertion.
\end{proof}

Finally, $d_{ji}(S_i)=d_{ji}(S)$. This is clear if $d=d_{ji}(S)$ is zero.
Otherwise, by (LP1), the least and greatest exponents of $x_i$ in $f^j$
are $0$ and $d$. In \eqref{eq:sub}, $x_i^p$ becomes $Z^p y_i^{-p}$.
Since $Z$ involves no $y_i$, cancelling its factors leaves the least
and greatest exponents of $y_i$ at $-d$ and $0$. Normalisation adds
$d$ to each exponent, giving degree $d$.

%% file: sections/03-sphere.tex
\section{The cluster complex as a triangulated sphere}\label{sec:sphere}

We now show that the rank two cycles in a finite pattern of rank three
bound the facets of a simple three-polytope.
Example~\ref{ex:prism} follows one seed through the proof.

Fix a mutation pattern of rank three. Write $[u]$ for the association
class of a cluster variable $u$ and
$[\mathbf q]=\{[u],[v],[w]\}$ for the class of a cluster
$\mathbf q=\{u,v,w\}$. The \emph{cluster complex} $\Cplx$ is the
simplicial complex with these variable classes as vertices. A set of
vertices is a simplex if it is contained in a single cluster class.
Thus the maximal simplices are triangles, one for each cluster class,
and their edges are the pairs of variables occurring together in a
cluster. We usually omit the brackets.

The \emph{link} of a vertex $u$ is the graph whose vertices are the
neighbours of $u$, with an edge $vw$ for each triangle $\{u,v,w\}$.
Thus each triangle containing $u$ contributes its side opposite $u$
to the link. The \emph{valence} of $u$ is the number of its neighbours.
When the link is a cycle, its length is the valence of $u$.

We obtain the \emph{geometric realisation} $|\Cplx|$ by taking a
Euclidean triangle for each cluster class and identifying all vertices
and edges with the same labels. We say that $\Cplx$ triangulates the
two-sphere if $|\Cplx|$ is homeomorphic to the unit sphere in $\R^3$.

The \emph{exchange graph} joins two cluster classes if they differ by
one mutation. This is well defined by Lemma~\ref{lem:rigid}. The
\emph{dual graph} of $\Cplx$ joins two triangles if they share an edge.
Since mutation retains two variables, adjacent clusters give adjacent
triangles.

To prove the converse, glue the triangles by mutation to form a space $X$.
We call a vertex of an individual triangle before gluing a \emph{corner}.
Each corner is labelled by a cluster variable. Mutation at $u$ in
$\{u,v,w\}$ glues the two copies of $vw$ by matching labels.
The natural map $X\to|\Cplx|$ preserves labels. We must show that
all corners labelled $u$ give one vertex of $X$, and similarly for edges.
We use leading exponents, which also determine the vertices in
Section~\ref{sec:count}.

\begin{thm}\label{thm:sphere}
For a finite type LP algebra of rank three, $\Cplx$ is a triangulated
two-sphere. Its triangles are the clusters, and two of them meet along
an edge precisely when they differ by a mutation.
\end{thm}

In rank three, Fomin and Zelevinsky's hypotheses
\cite[(2.1)--(2.3)]{fomin2002cluster2} require each edge to lie in exactly two
triangles and the dual graph to be connected, even when restricted to
triangles through a fixed vertex. Our rank two cycles are their
\emph{geodesic loops}. For finite patterns we deduce these properties
from mutation by mapping $X$ to the sphere.

\subsection{Gluing the triangles}

Fix $u$ and form a graph on the corners labelled $u$. Join two corners
if a single gluing identifies them. Gluings preserve labels, so two
such corners represent the same vertex of $X$ precisely when a path
joins them. Each connected component thus gives one vertex labelled $u$.

\begin{lem}\label{lem:gluing}
For a finite pattern, $X$ is a compact connected surface without boundary.
At each vertex the corners form a cycle of length $3$, $4$, $5$, $6$, or $8$.
\end{lem}
\begin{proof}
Each side has a unique partner by Lemmas~\ref{lem:mutationproperties}
and~\ref{lem:rigid}. The two sides at each corner lead to distinct
triangles, since algebraic independence and the exchange relation
preclude a mutation partner from being associated to any member of
the old cluster. Each node of our
finite graph therefore has degree two. Following a component around
its cycle amounts to alternating the two mutations fixing $u$, so
Lemma~\ref{lem:cycles} gives its length. We do not yet know whether all
corners labelled $u$ lie in the same component.

Take equilateral triangles of side length one and fix $0<\varepsilon<1/2$.
At each corner, draw an arc of radius $\varepsilon$ centred at that corner.
In each cycle, the gluings join these arcs end to end to form a circle.
The corresponding sectors therefore form a disc neighbourhood of the
vertex in $X$. The same holds inside each triangle and along each side.
The space $X$ is compact as a finite union of closed triangles and
connected since the mutation pattern is connected.
\end{proof}

\begin{figure}[!ht]
\centering
\input{figures/prism-gluing}
\caption{Gluing the two discs along their boundaries. The bold side is $u_0u_1$.}
\label{fig:prism-gluing}
\end{figure}
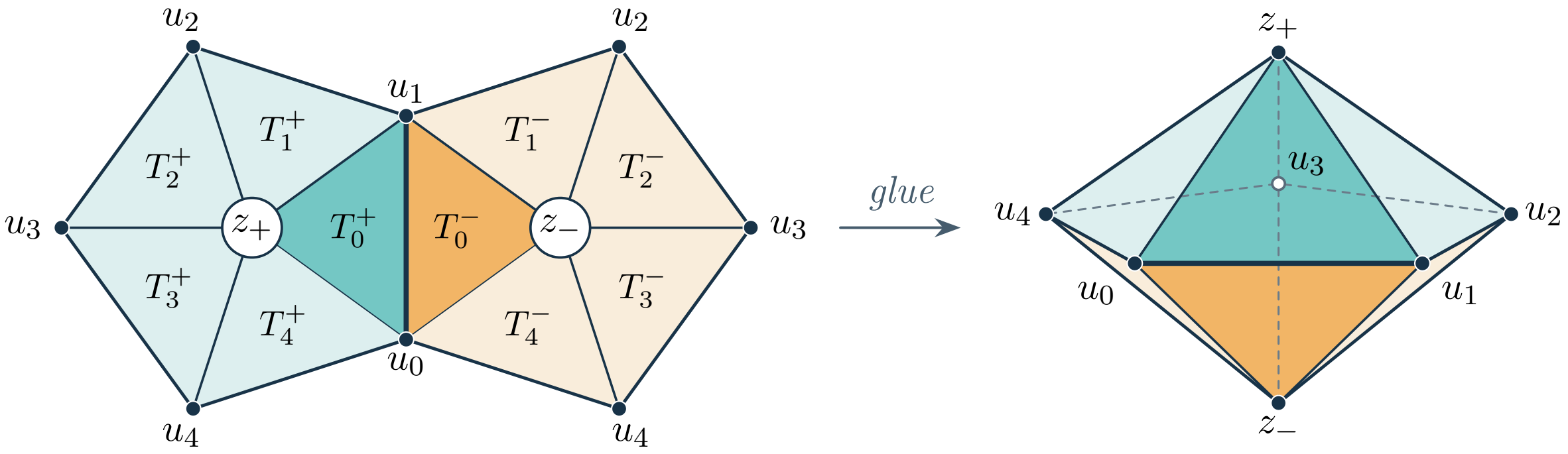

\begin{example}[The two pentagonal discs]\label{ex:prism}
Consider the seed $\{(x,1+y),(y,1+x),(z,2)\}$ over $\Z$.
Mutation in the third direction interchanges $z_+=z$ and $z_-=2/z$.
Starting with $u_0=x$ and $u_1=y$, mutate at $x$ to obtain
$u_2=(1+y)/x$. In \eqref{eq:sub}, $1+x$ becomes $1+1/u_2$, so the
new exchange polynomial at $y$ is $1+u_2$. Continuing alternately gives
$u_{r-1}u_{r+1}=1+u_r$. The sequence has period five, with
\[
 (u_0,u_1,u_2,u_3,u_4)
 =\left(x,y,\frac{1+y}{x},\frac{1+x+y}{xy},\frac{1+x}{y}\right).
\]
The ten clusters are $T_r^\pm=\{u_r,u_{r+1},z_\pm\}$, with subscripts
modulo five. These are distinct, and mutation changes the sign or
moves $r$ one step in either direction. For each sign, gluing
$T_r^\pm$ to $T_{r+1}^\pm$ along $u_{r+1}z_\pm$ gives a disc. Mutation at $z_+$ glues $T_r^+$ to $T_r^-$
along $u_ru_{r+1}$ for each $r$. Thus $X$ is the boundary of a pentagonal
bipyramid (Figure~\ref{fig:prism-gluing}).

At $z_+$ we meet the five triangles $T_0^+,\ldots,T_4^+$ in order.
At $u_0$ the cycle runs through $T_0^+,T_4^+,T_4^-,T_0^-$, crossing
from one disc to the other twice.
\end{example}

\newtheorem*{prismexample}{Example~\ref{ex:prism}}

\subsection{Leading exponents and the map to the sphere}

Fix an initial labelled cluster. For a nonzero Laurent polynomial $P$
in this cluster, let $g(P)$ be its lexicographically largest exponent vector.
Leading terms multiply, so $g(P/Q)=g(P)-g(Q)$ is well defined on
$\F^\times$ and constant on association classes.

\begin{lem}\label{lem:leading}
In any cluster $\{x_1,x_2,x_3\}$ the vectors $g_i=g(x_i)$ form a basis
of $\Z^3$. Under mutation at $i$, the new vector is
\begin{equation}\label{eq:leading}
 g(y_i)=-g_i+
 \max_{(a,b)\in P^i}^{\rm lex}
 \bigl((a-e_{ij})g_j+(b-e_{ik})g_k\bigr),
\end{equation}
where $P^i=\Newt(f^i)$ is the convex hull of the exponent vectors
of $f^i$ in the ordered coordinates $(x_j,x_k)$.
This holds even in an infinite pattern.
\end{lem}
\begin{proof}
Initially the vectors form the standard basis. Suppose they form a
basis before a mutation. A monomial $\prod_r x_r^{m_r}$ has leading
vector $\sum_r m_r g_r$. By independence of the $g_r$, distinct
monomials of $\hf i$ have distinct leading vectors. Thus the greatest
term cannot cancel, and $x_i y_i=\hf i$ gives \eqref{eq:leading}.
Taking the convex hull preserves the maximum, which occurs at a vertex.
The new vector is $-g_i$ plus an integral combination of $g_j$ and $g_k$,
so we again have a basis. This proves the claim by induction.
\end{proof}

\begin{prismexample}[The leading vectors]
Take lexicographic order on $(x,y,z)$. The first mutation gives
$g(u_2)=-g(x)+g(y)=(-1,1,0)$. Since this vector is less than zero,
the constant term of $1+u_2$ gives the maximum at the next step.
Thus $g(u_3)=-g(y)$, in agreement with the leading term $x/(xy)$
of $u_3$. The complete list is
\[
\begin{array}{c@{\qquad}ccccc}
r & 0 & 1 & 2 & 3 & 4\\
\midrule
g(u_r) & (1,0,0) & (0,1,0) & (-1,1,0) & (0,-1,0) & (1,-1,0)
\end{array}
\qquad g(z_\pm)=(0,0,\pm1).
\]
\end{prismexample}

\begin{lem}\label{lem:spherical}
Sending a point of a triangle of $X$ with barycentric coordinates
$(t_1,t_2,t_3)$ to the radial projection of $\sum_i t_i g_i$ defines
a continuous map $\Phi\colon X\to S^2$. It maps each triangle
homeomorphically onto a spherical triangle and is a local
homeomorphism away from the vertices.
\end{lem}
\begin{proof}
The maps agree on glued sides. By Lemma~\ref{lem:leading} the $g_i$
form a basis, so every ray in their cone meets their convex hull
exactly once. This gives the homeomorphism on each triangle.
By \eqref{eq:leading} the mutation partners lie on opposite sides of
the plane spanned by the retained vectors. Thus the images cover a
neighbourhood of each interior point of the common side exactly once.
\end{proof}

\begin{prismexample}[Two adjacent triangles]
The images of $T_0^+$ and $T_0^-$ are the two spherical octants with
first and second coordinates nonnegative. They share the quarter
of the equator from $g(u_0)$ to $g(u_1)$, with $g(z_+)$ and $g(z_-)$
at the two poles.
\end{prismexample}

\subsection{The winding number at a vertex}

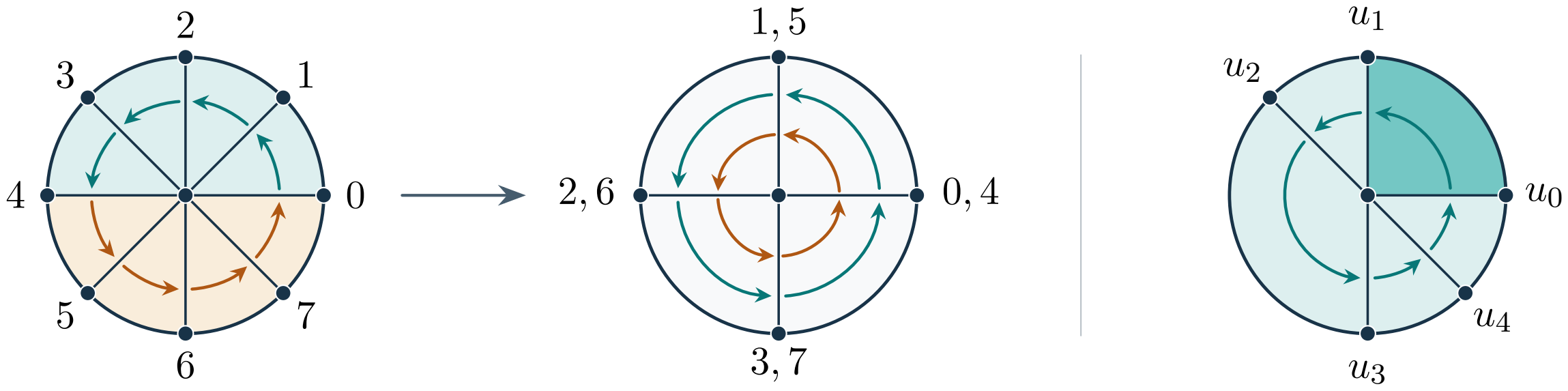
\begin{figure}[!ht]
\centering
\input{figures/prism-winding}
\caption{The hypothetical double turn (left and centre) and one turn at $z_+$ (right).}
\label{fig:winding}
\end{figure}

Lemma~\ref{lem:spherical} still allows non-adjacent triangles to have
overlapping images near a vertex. If eight triangles each contributed
an angle of $\pi/2$ there, the first four would make a full turn and
the next four would cover the same sectors again (Figure~\ref{fig:winding}).

Fix a vertex $p$ of $X$ with vector $g$, and let $f$ be the length of
the cycle of corners representing $p$. Enumerate the edges incident
to $p$ in cyclic order. In the quotient $\R^3/\R g$, write
$v_0,\ldots,v_{f-1}$ for the projected vectors of their other endpoints
in this order. Subscripts are read modulo $f$. At step $t$ we replace
the neighbour at $t-1$ by the one at $t+1$, retaining the neighbour
at $t$. Projecting \eqref{eq:leading} gives
\begin{equation}\label{eq:rec}
 v_{t+1}=-v_{t-1}+a_t v_t ,
\end{equation}
where $a_t$ is the exponent of the variable at $t$ in the monomial
of the exchange Laurent polynomial selected by \eqref{eq:leading}.

Consecutive vectors are independent by Lemma~\ref{lem:leading}, and
\eqref{eq:rec} gives $\det(v_t,v_{t+1})=\det(v_{t-1},v_t)$.
Orient the quotient so that these determinants are positive and
choose a Euclidean metric. The angles $\theta_t$ from $v_t$ to
$v_{t+1}$ lie in $(0,\pi)$. Since the sequence of rays closes,
$\sum_t\theta_t=2\pi w$ for a positive integer $w$, the
\emph{winding number} at $p$.

\begin{lem}\label{lem:turns}
If $w>1$, then $w=2$, $f=8$, and $a_t=0$ for every $t$.
\end{lem}
\begin{proof}
For $f\le4$ we have $\sum_t\theta_t<4\pi$. For $f>4$ both moving
degrees are positive by Lemma~\ref{lem:cycles}, so \eqref{eq:order}
gives $a_t\ge0$. By \eqref{eq:rec},
$\det(v_{t-1},v_{t+1})=a_t\det(v_{t-1},v_t)$.
Hence $\theta_{t-1}+\theta_t\le\pi$, with equality precisely when
$a_t=0$. Summing gives $2\pi w\le f\pi/2\le4\pi$.
If $w>1$, both inequalities are equalities.
\end{proof}

\begin{prismexample}[One turn at the north pole]
At $z_+$ the quotient is the $xy$-plane. The rays through the
projections of $g(u_0),\ldots,g(u_4)$ have angles
$0,\pi/2,3\pi/4,3\pi/2,7\pi/4$ in order. They make one turn.
The two sectors on either side of $u_3$ have angles $3\pi/4$ and $\pi/4$.
\end{prismexample}

In the case $w=2$, \eqref{eq:rec} gives $v_{t+2}=-v_t$, so $v_{t+4}=v_t$.
To rule out this second turn, we compare three successive mutations.

\begin{lem}\label{lem:adjacent}
Suppose $f>4$. Let the mutations at steps $t-1,t,t+1$ be $j,i,j$,
respectively, and use the seed just before step $t$ to compute $d_{ji}$.
Then
\[
 a_t=0\quad\Longrightarrow\quad a_{t-1}+a_{t+1}=d_{ji}>0.
\]
\end{lem}
\begin{proof}
Write $k$ for the fixed position and put
$f^j=\sum_{q=0}^{d_{ji}} b_q(x_k)x_i^q$. Let $q_*$ index the nonzero
summand of greatest leading vector. It is unique since $g_i,g_k$ are
independent. The preceding mutation at $j$
kept the exchange polynomial at $j$ and both its input variables.
Since both moving degrees are positive, $\hf j$ has no $x_i$-denominator.
Its possible $x_k$-denominator shifts all leading vectors equally.
Consequently $a_{t-1}=q_*$.

Suppose $a_t=0$. There is no $x_j$-denominator in $\hf i$, so
$Z=\hf i|_{x_j\leftarrow0}$ retains the leading term of $\hf i$.
Since $x_i y_i=\hf i$, we have $g(Z/y_i)=g_i$. Thus replacing
$x_i$ by $Z/y_i$ in \eqref{eq:sub} preserves the leading vector of
each nonzero summand. Clearing the $y_i$-denominator gives
\[
 y_i^{d_{ji}} f^j\big|_{x_i\leftarrow Z/y_i}
   =\sum_{q=0}^{d_{ji}} b_q(x_k) Z^q y_i^{d_{ji}-q}.
\]
The same summand still leads, now with $y_i$-exponent $d_{ji}-q_*$.
The constant term in $y_i$ is $b_{d_{ji}}Z^{d_{ji}}\ne0$. Hence all
remaining factors introduced or removed in the polynomial update
belong to $K(x_k)^\times$ and shift every leading vector equally.
Finally $f_i^i$ still involves $x_j$, so the new exchange Laurent
polynomial at $j$ has no $y_i$-denominator. Thus
$a_{t+1}=d_{ji}-q_*$, as required.
\end{proof}

\begin{prismexample}[Three successive mutations]
At $z_+$, \eqref{eq:rec} gives $(a_0,a_1,a_2,a_3,a_4)=(1,1,0,0,1)$.
Consider step $2$, replacing $u_1$ by $u_3$ while retaining $u_2$.
The constant term of $1+u_2$ leads, so $a_2=0$ and $Z=1$.
The exchange polynomial at $u_2$ changes from $1+u_1$ to $1+u_3$,
since $1+1/u_3$ is multiplied by $u_3$. The leading term changes
from $u_1$ to $1$, giving $a_1+a_3=1+0=1$.
\end{prismexample}

\begin{lem}\label{lem:local}
The map $\Phi$ is a local homeomorphism at every vertex of $X$.
\end{lem}
\begin{proof}
By Lemma~\ref{lem:turns}, a second turn would require $f=8$ with all
$a_t=0$, contradicting Lemma~\ref{lem:adjacent}. Thus the projected
sectors at each vertex $p$ make exactly one turn.

Intersect the cones on the triangles incident to $p$ with a plane
through $g$ transverse to $\R g$. Near $g$, projection to $\R^3/\R g$
identifies these intersections with the sectors between consecutive
$v_t$. They cover a disc once, with successive sectors glued along their
common ray. Radial projection maps a neighbourhood of $g$ in the plane
homeomorphically onto a neighbourhood of $\Phi(p)$ on the sphere.
\end{proof}

\begin{prismexample}[A neighbourhood of $u_0$]
Modulo $\R g(u_0)$, the vectors of $u_1,z_+,u_4,z_-$ project to
$(1,0),(0,1),(-1,0),(0,-1)$ in the $yz$-plane. Thus the four triangles
at $u_0$ in Figure~\ref{fig:prism-gluing} give the four quadrants,
each exactly once.
\end{prismexample}

\subsection{The cluster complex and its dual polytope}

\begin{proof}[Proof of Theorem~\ref{thm:sphere}]
By Lemmas~\ref{lem:spherical} and~\ref{lem:local}, $\Phi$ is a local
homeomorphism. Its image is open and, by compactness of $X$
(Lemma~\ref{lem:gluing}), closed in $S^2$. Thus $\Phi$ is surjective.
A surjective local homeomorphism from a compact surface is a covering.
Since $X$ is connected and $S^2$ is simply connected, $\Phi$ is a
homeomorphism.

Vertices with the same label have the same image under $\Phi$, and
edges with the same endpoints map to the same shorter great-circle arc.
By injectivity, the map $X\to|\Cplx|$ makes no further identifications.
Thus it is a homeomorphism, and two triangles share an edge precisely
when mutation glues them along it.
\end{proof}

By Steinitz's theorem \cite[Lecture~4]{ziegler}, $\Cplx$ bounds a
convex three-polytope. With the origin in its interior, its polar is
the exchange polytope. The triangles around $u$ give, in order, the
vertices of the facet corresponding to $u$.

\begin{cor}\label{cor:euler}
If there are $N$ clusters, the exchange polytope has $3N/2$ edges and
$2+N/2$ facets. Writing $\ell_i(S)$ for the link length at position
$i$ of $S$, we have
\[
 \sum_{[S]}\left(\sum_{i=1}^3\frac1{\ell_i(S)}-\frac12\right)=2.
\]
\end{cor}
\begin{proof}
Each triangle has three sides and each side belongs to two triangles.
Weighting the corners at a vertex of valence $f$ by $1/f$ counts the
vertex once. Both assertions follow from Euler's formula.
\end{proof}

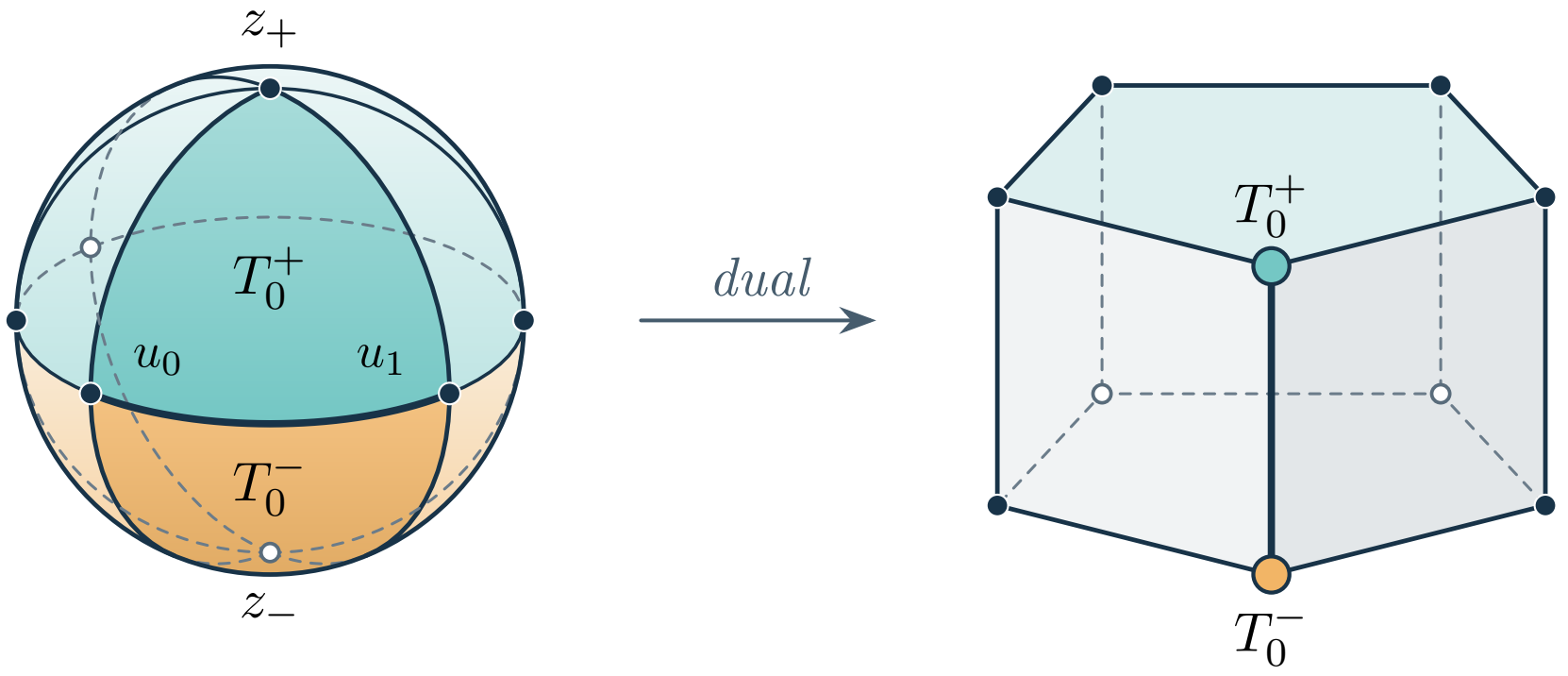
\begin{figure}[!ht]
\centering
\setlength{\abovecaptionskip}{5pt}
\input{figures/prism-sphere}
\caption{The arc $u_0u_1$ is dual to the prism edge joining $T_0^+$ to $T_0^-$.}
\label{fig:prism-sphere}
\end{figure}

\begin{prismexample}[The dual prism]
The two discs map to hemispheres. The links of $z_\pm$ are pentagons,
and the link of each $u_r$ is the square $u_{r-1},z_+,u_{r+1},z_-$.
The dual pentagonal prism (Figure~\ref{fig:prism-sphere}) has ten vertices,
fifteen edges, and seven facets. The sum in Corollary~\ref{cor:euler}
is $10(\frac15+\frac14+\frac14-\frac12)=2$.
\end{prismexample}

%% file: figures/prism-gluing.tex
\begin{tikzpicture}[x=1cm,y=1cm,line join=round,line cap=round,
                    every node/.style={font=\small,inner sep=1.6pt}]
\input{figures/prism-style}
\def\r{1.90}
\foreach \side/\sgn/\sign/\tint/\focus in
  {N/1/+/sea/tealface,S/-1/-/sand/amberface}{
  \coordinate (\side) at ({-\sgn*\r*cos(36)},0);
  \foreach \i in {0,...,4}{
    \coordinate (\side\i) at
      ($(\side)+({\sgn*\r*cos(72*\i-36)},{\r*sin(72*\i-36)})$);
  }
  \foreach \i [evaluate=\i as \j using {int(mod(\i+1,5))}] in {0,...,4}{
    \ifnum\i=0
      \fill[\focus] (\side)--(\side\i)--(\side\j)--cycle;
    \else
      \fill[\tint] (\side)--(\side\i)--(\side\j)--cycle;
    \fi
    \draw[rib] (\side)--(\side\i);
    \draw[rim] (\side\i)--(\side\j);
    \node[font=\footnotesize] at
      ($(\side)+({\sgn*1.02*cos(72*\i)},{1.02*sin(72*\i)})$)
      {$T_{\i}^{\sign}$};
  }
  \node[pole] at (\side) {$z_{\sign}$};
  \foreach \i in {2,3,4}{
    \node[point] at (\side\i) {};
    \node at ($(\side)+({\sgn*2.28*cos(72*\i-36)},{2.18*sin(72*\i-36)})$)
       {$u_{\i}$};
  }
}
\draw[seam] (N0)--(N1);
\node[point] at (N0) {};\node[below=2pt] at (N0) {$u_0$};
\node[point] at (N1) {};\node[above=2pt] at (N1) {$u_1$};

\draw[ink!80, -{Stealth[length=2.6mm,width=1.9mm]},line width=.75pt]
  (4.33,0)--(5.53,0) node[midway,above=3pt,font=\small\itshape] {glue};

\begin{scope}[shift={(8.70,0)}]
  \coordinate (N) at (0,1.75);
  \coordinate (S) at (0,-1.75);
  \foreach \i in {0,...,4}{
    \coordinate (p\i) at ({2.44*sin(72*\i-36)},{-.44*cos(72*\i-36)});
  }
  \foreach \pole/\tint/\focus in {N/sea/tealface,S/sand/amberface}{
    \fill[\tint] (\pole)--(p4)--(p0)--(p1)--(p2)--cycle;
    \fill[\focus] (\pole)--(p0)--(p1)--cycle;
    \draw[back] (\pole)--(p3);
  }
  \draw[back] (p2)--(p3)--(p4);
  \draw[rim] (N)--(p2)--(S)--(p4)--cycle;
  \draw[rib] (N)--(p0)--(S)--(p1)--cycle;
  \draw[rim] (p4)--(p0)--(p1)--(p2);
  \draw[seam] (p0)--(p1);
  \foreach \v/\at/\lab in {N/above/z_+,S/below/z_-,
    p2/right/u_2,p4/left/u_4}{
    \node[point] at (\v) {};
    \node[\at=2pt] at (\v) {$\lab$};
  }
  \node[point] at (p0) {};
  \node[point] at (p1) {};
  \node[below left=5pt] at (p0) {$u_0$};
  \node[below right=5pt] at (p1) {$u_1$};
  \node[rear] at (p3) {};
  \node[above right=1pt] at (p3) {$u_3$};
\end{scope}
\end{tikzpicture}

%% file: figures/prism-winding.tex
\begin{tikzpicture}[x=1cm,y=1cm,line cap=round,line join=round,
                    every node/.style={font=\small,inner sep=1.6pt}]
\input{figures/prism-style}
\definecolor{outward}{HTML}{087777}
\definecolor{returning}{HTML}{AF5713}
\tikzset{turn/.style={line width=.85pt,-{Stealth[length=1.6mm,width=1.48mm]}}}
\begin{scope}[x=1.34cm,y=1.34cm]
  \fill[sea] (0,0)--(1,0) arc[start angle=0,end angle=180,radius=1]--cycle;
  \fill[sand] (0,0)--(-1,0) arc[start angle=180,end angle=360,radius=1]--cycle;
  \draw[rim] (0,0) circle[radius=1];
  \foreach \i in {0,...,7}{
    \pgfmathsetmacro{\a}{45*\i}
    \draw[rib] (0,0)--(\a:1);
    \node[point] at (\a:1) {};
    \node at (\a:1.23) {$\i$};
    \ifnum\i<4\def\track{outward}\else\def\track{returning}\fi
    \draw[turn,\track] ({\a+4}:.68)
        arc[start angle={\a+4},end angle={\a+41},radius=.68];
  }
  \node[point] at (0,0) {};
\end{scope}
\draw[ink!80,-{Stealth[length=2.7mm,width=2mm]},line width=.8pt]
  (2.10,0)--(3.30,0);
\begin{scope}[shift={(5.75,0)},x=1.34cm,y=1.34cm]
  \fill[ink!3] (0,0) circle[radius=1];
  \draw[rim] (0,0) circle[radius=1];
  \foreach \i/\j in {0/4,1/5,2/6,3/7}{
    \pgfmathsetmacro{\a}{90*\i}
    \draw[rib] (0,0)--(\a:1);
    \node[point] at (\a:1) {};
    \node at ({1.39*cos(\a)},{1.23*sin(\a)}) {$\i,\j$};
    \foreach \r/\track in {.73/outward,.44/returning}{
      \draw[turn,\track] ({\a+4}:\r)
           arc[start angle={\a+4},end angle={\a+86},radius=\r];
    }
  }
  \node[point] at (0,0) {};
\end{scope}
\draw[ink!30,line width=.4pt] (8.68,-1.36)--(8.68,1.36);
\begin{scope}[shift={(11.46,0)},x=1.34cm,y=1.34cm]
  \fill[sea] (0,0) circle[radius=1];
  \fill[tealface] (0,0)--(1,0) arc[start angle=0,end angle=90,radius=1]--cycle;
  \draw[rim] (0,0) circle[radius=1];
  \foreach \i/\a in {0/0,1/90,2/135,3/270,4/315}{
    \draw[rib] (0,0)--(\a:1);
    \node[point] at (\a:1) {};
    \node at (\a:1.28) {$u_\i$};
  }
  \node[point] at (0,0) {};
  \foreach \a/\b in {0/90,90/135,135/270,270/315,315/360}{
    \draw[turn,outward] ({\a+5}:.60)
         arc[start angle={\a+5},end angle={\b-5},radius=.60];
  }
\end{scope}
\end{tikzpicture}

%% file: figures/prism-sphere.tex
\begin{tikzpicture}[x=1cm,y=1cm,line cap=round,line join=round,
                    every node/.style={font=\small,inner sep=1.6pt}]
\input{figures/prism-style}
\begin{scope}[shift={(5.58,0)},x=1.78cm,y=1.78cm]
  \pgfmathsetmacro{\se}{sin(24)}
  \pgfmathsetmacro{\ce}{cos(24)}
  \pgfmathsetmacro{\cutlat}{atan(cos(45)*\ce/\se)}
  \pgfmathsetmacro{\cutarc}{asin(sin(45)*cos(\cutlat))}
  \def\mer#1#2#3{plot[variable=\t,domain=#2:#3,samples=33]
    ({sin(#1)*cos(\t)},{\ce*sin(\t)-\se*cos(#1)*cos(\t)})}
  \def\follow#1#2#3{-- plot[variable=\t,domain=#2:#3,samples=33] ({sin(#1)*cos(\t)},{\ce*sin(\t)-\se*cos(#1)*cos(\t)})}
  \def\equator#1#2{plot[variable=\t,domain=#1:#2,samples=37]
    ({sin(\t)},{-\se*cos(\t)})}
  \shade[top color=sea!55,bottom color=tealface!63] (0,0) circle[radius=1];
  \shade[top color=sand,bottom color=amberface!60]
    \equator{-90}{90} arc[start angle=0,end angle=-180,radius=1]--cycle;
  \shade[top color=tealface!62,bottom color=tealface]
    \equator{-45}{45} \follow{45}{0}{90} \follow{-45}{90}{0} -- cycle;
  \shade[top color=amberface!82,bottom color=amberface!92!ink]
    \equator{-45}{45} \follow{45}{0}{-\cutlat}
    arc[start angle={-90+\cutarc},end angle={-90-\cutarc},radius=1]
    \follow{-45}{-\cutlat}{0} -- cycle;
  \draw[back] \equator{90}{270};
  \foreach \a in {-45,45}{
    \draw[back] \mer{\a}{-90}{-\cutlat};
    \draw[rim] \mer{\a}{-\cutlat}{90};
  }
  \foreach \a in {-90,90}{
    \draw[back] \mer{\a}{-90}{0};
    \draw[rib] \mer{\a}{0}{90};
  }
  \draw[back] \mer{-135}{-90}{\cutlat};
  \draw[rib] \mer{-135}{\cutlat}{90};
  \draw[rim] (0,0) circle[radius=1];
  \draw[rib] \equator{-90}{90};
  \draw[seam] \equator{-45}{45};
  \foreach \a in {-90,-45,45,90}{
    \node[point] at ({sin(\a)},{-\se*cos(\a)}) {};
  }
  \node[rear] at ({sin(-135)},{-\se*cos(-135)}) {};
  \node[point] at (0,\ce) {};
  \node[rear] at (0,-\ce) {};
  \node[above=2pt] at (0,1) {$z_+$};
  \node[below=2pt] at (0,-1) {$z_-$};
  \node[font=\footnotesize] at (-.44,-.155) {$u_0$};
  \node[font=\footnotesize] at (.44,-.155) {$u_1$};
  \node at (0,.17) {$T_0^+$};
  \node at (0,-.645) {$T_0^-$};
\end{scope}

\draw[ink!80,-{Stealth[length=2.6mm,width=1.9mm]},line width=.75pt]
  (8.18,0)--(9.83,0) node[midway,above=3pt,font=\small\itshape] {dual};

\begin{scope}[shift={(12.60,0)}]
  \foreach \i in {0,...,4}{
    \coordinate (a\i) at ({2.02*sin(72*\i)},{1.08-.70*cos(72*\i)});
    \coordinate (b\i) at ({2.02*sin(72*\i)},{-1.08-.70*cos(72*\i)});
  }
  \fill[sea] (a0)--(a1)--(a2)--(a3)--(a4)--cycle;
  \fill[ink!6] (a4)--(a0)--(b0)--(b4)--cycle;
  \fill[ink!12] (a1)--(a0)--(b0)--(b1)--cycle;
  \draw[back] (b1)--(b2)--(b3)--(b4) (a2)--(b2) (a3)--(b3);
  \draw[rim] (a0)--(a1)--(a2)--(a3)--(a4)--cycle
    (a4)--(b4)--(b0)--(b1)--(a1);
  \draw[seam] (a0)--(b0);
  \foreach \i in {1,2,3,4}{\node[point] at (a\i) {};}
  \foreach \i in {1,4}{\node[point] at (b\i) {};}
  \foreach \i in {2,3}{\node[rear] at (b\i) {};}
  \node[point,fill=tealface,draw=ink,line width=.8pt,minimum size=7.2pt] at (a0) {};
  \node[point,fill=amberface,draw=ink,line width=.8pt,minimum size=7.2pt] at (b0) {};
  \node[above=4pt] at (a0) {$T_0^+$};
  \node[below=4pt] at (b0) {$T_0^-$};
\end{scope}
\end{tikzpicture}

%% file: sections/04-boundary.tex
\section{Constant exchange polynomials and weak seeds}\label{sec:boundary}
In Section~\ref{sec:sphere} we showed that every finite type LP algebra
of rank three has an exchange polytope. We now ask which simple
three-polytopes arise in this way.

The \emph{dependency graph} of a seed has vertices $1$, $2$, and $3$,
with an arrow $i\to j$ if and only if $x_j$ occurs in $f^i$, that is,
if $d_{ij}>0$. We call a seed \emph{weak} if its dependency graph is
not strongly connected, and \emph{strong} otherwise. A pattern is
\emph{all-strong} if every seed is strong.

Consider again the seed
$\{(x,1+y),(y,1+x),(z,2)\}$ of Example~\ref{ex:prism}. The exchange
polynomial at $z$ is constant, and $z$ occurs in no exchange polynomial.
Thus the third row and the third column of the degree matrix $(d_{ij})$
both vanish. Hence vertex $3$ is isolated and the seed is weak.

If row $i$ or column $i$ vanishes, then $d_{ij}d_{ji}=0$ for each
$j\ne i$. By Lemma~\ref{lem:cycles}, the two facets meeting along the
edge corresponding to mutation at $i$ are therefore triangles or
quadrilaterals. In Figure~\ref{fig:prism-sphere}, the edge joining
$T_0^+$ to $T_0^-$ lies in two quadrilateral facets.

We treat constant exchange polynomials separately, since they become
units over the field of fractions $K$. In their absence, we show that
passing from $A$ to $K$ preserves the exchange polytope.
We then use the vertex links in $\Cplx$ to classify the polytopes
arising from the remaining patterns containing a weak seed.
This leaves only the all-strong patterns.

\subsection{Constant exchange polynomials}
Mutation preserves the property of being a constant exchange polynomial.
Indeed, a constant exchange polynomial is unchanged up to association.
If a nonconstant exchange polynomial changes, it retains positive
degree in the mutated coordinate.

Passing from $A$ to $K$ simplifies the cancellation step in mutation.
Since every nonzero element of $A$ becomes a unit, we need only
consider the nonconstant prime factors of $Z$ in \eqref{eq:sub}.
We must check, however, that any two cluster variables associated
over $K$ were already associated over $A$.

\begin{prop}\label{prop:ufd}
If all exchange polynomials are nonconstant, passage from $A$ to $K$ preserves the
normalised mutation pattern. If some exchange polynomial is constant, the only
possible finite types are the tetrahedron and the prisms over polygons
of lengths $3$, $4$, $5$, $6$, or $8$.
\end{prop}
\begin{proof}
A nonconstant irreducible element of $A[\mathbf x]$ is primitive and remains
irreducible over $K$ by Gauss's lemma. Its divisibility in
\eqref{eq:order} is unchanged. Localising commutes with the cancellation
step up to elements of $K^\times$, since the prime factors which become
units are coefficient factors. Thus we can use the same mutation paths
over $K$. If $v=cu$ with $c\in K^\times$ for two original cluster
variables, the Laurent phenomenon in a cluster containing $u$ forces
$c\in A$. Reversing the roles gives $c^{-1}\in A$. No further
identifications result. Conversely every mutation path over $K$
lifts by following the same labels over $A$, since the choices differ
only by units over $K$. Rigidity identifies the seed classes at
corresponding clusters.

Now suppose that some exchange polynomial is constant. If all
three are associated constants, choose a common value $p$. Then
$\hf i=p/(x_jx_k)$, and each mutation replaces a variable by the
missing member of $\{x_1,x_2,x_3,p/(x_1x_2x_3)\}$. This gives the
tetrahedron.

In every other case choose a direction $i$ as follows. If some
constant exchange polynomial has no associate among the other two,
take its label. Otherwise, two exchange polynomials are associated
constants, and the third is nonconstant. Take the label of the third.
This choice has the same property throughout the pattern. By
Lemma~\ref{lem:cycles}, both pairs involving $i$ have period four
at every seed.

A square returns with the original labels, so $\mu_i$ commutes with
both other mutations on labelled seed classes. Move all occurrences
of $\mu_i$ to the end of a mutation sequence and cancel consecutive
pairs. Every cluster therefore lies on the rank two polygon with
$x_i$ fixed, or is obtained by mutating at $i$ on that polygon.
Commuting $\mu_i$ to the beginning instead shows that the images
all contain the same mutation partner $y_i$. None contains $x_i$,
since mutation replaces $x_i$ and retains the other two variables.
Mutating the common variable $y_i$ recovers each original cluster,
so the images are distinct. Commutation gives the corresponding polygon edges on
the second set, so the exchange graph is the graph of a prism. The
two polygonal faces and the intervening squares give its facets.
\end{proof}

Over $\Z$ the triples $(2,2,2)$, $(2,2,3)$, and $(2,3,5)$ realise the
tetrahedron, triangular prism, and cube, respectively. The remaining
prisms occur over $\Q$.

\subsection{Patterns containing a weak seed}
We now assume that all exchange polynomials are nonconstant.
By Proposition~\ref{prop:ufd}, we may take $A=K$.
Every vertex of the dependency graph has an outgoing edge.
On three vertices the graph is therefore strongly connected if and only
if each vertex also has an incoming edge. Indeed, a source or sink component of size one
would violate one of these requirements, and two disjoint components of
size at least two are impossible. A weak seed has exactly one empty
column $i$ in the degree matrix. The exchange polynomials at $j$ and $k$ then have the form
$f^j=Q(x_k)$ and $f^k=P(x_j)$, with $P,Q$ nonconstant.

\begin{lem}\label{lem:boundary}
In a pattern containing a weak seed, every strong seed has, up to
permutation and coefficient units, the form
\begin{equation}\label{eq:boundary}
 f^i=f^k=Q(x_j),\qquad f^j=P(x_i x_k).
\end{equation}
Mutation at $i$ or $k$ gives a weak seed. Mutation at $j$ preserves
this form.
\end{lem}
\begin{proof}
Suppose mutation at $i$ takes a strong seed to a weak one. Column $i$
cannot become empty. Say column $k$ becomes empty. Since $f^i$ stays
fixed, $f^i=Q(x_j)$. The edge $j\to k$ disappears, so $f^j$ must
involve $x_i$ as well as $x_k$. The substitution into $f^j$ is
\[
 x_i\longleftarrow Q(0)x_k^{-e_{ik}}/y_i.
\]
Here $Q(0)\ne0$. The substituted value is a Laurent monomial times a field unit,
so there is no noncoordinate factor to cancel. Distinct exponent
pairs remain distinct under $(p,q)\mapsto(-p,q-e_{ik}p)$.
If $e_{ik}=0$ the span of the $x_k$-exponents would be unchanged. Hence $e_{ik}>0$. Formula~\eqref{eq:order} gives
$f^k\mid Q(x_j)$, so $f^i\sim_K f^k$ and $e_{ik}=1$.
For every exponent pair $(p,q)$ of $x_i,x_k$ in $f^j$ the difference
$q-p$ must now be the same. Both coordinate minima are zero, so
$q=p$. This gives \eqref{eq:boundary}.

Conversely, in \eqref{eq:boundary} the same substitution sends
$x_i x_k$ to $Q(0)/y_i$. After mutation all three exchange polynomials
are independent of $x_k$, so column $k$ becomes empty. Interchanging $i$ and
$k$ proves the other case. Mutation at $j$ reverses the two copies of $Q$ using the same
nonzero constant $P(0)$, so they remain associated. Follow any path
from a weak seed, applying reversibility at each entry into the strong
case. This proves the lemma.
\end{proof}

\begin{prop}\label{prop:weak}
The finite patterns over fields containing a weak seed give precisely
six types as the field varies. For each $f\in\{5,6,8\}$ there is one with
$2f$ clusters and one with $2f-2$.
\end{prop}
\begin{proof}
In the triangulated sphere of Theorem~\ref{thm:sphere}, call a vertex \emph{high} if its valence is at
least five and \emph{low} otherwise. We refer to a triangle as strong
or weak according to its seed. A weak triangle has just one high vertex, at the empty
column, of valence $f\in\{5,6,8\}$. The remaining vertices have valence
three or four. By Lemma~\ref{lem:boundary}, a strong triangle in this
pattern has valences $(f,f,3)$ for some such $f$. Its edge between high
vertices borders another strong triangle. Its other two sides border
weak triangles. Indeed, in \eqref{eq:boundary} the two equal
exchange polynomials give a triangular link at $j$. The other two
links have the same degree product $\deg P\deg Q>0$.

Take a weak triangle $(V,a,b)$, with $V$ high. Across $ab$ is another
weak triangle $(W,a,b)$ with $W$ high, since no strong triangle here
contains two low vertices. The two third vertices are distinct
because the sphere is simplicial. The link of $a$ contains the
path $V,b,W$. If its length is four, it closes through a fourth vertex
$c$. This vertex must be low, since otherwise $(V,a,c)$ would have two
high vertices and a vertex of valence four. We have obtained another
pair $(V,a,c),(W,a,c)$.

If the length is three, the link closes with the edge $VW$. The two
triangles on this edge are $(V,W,a)$ and $(V,W,c)$ with $c$ of valence
three. The link of $c$ is a triangle. Its edge $VW$ has a single
opposite vertex $d$ in that link. Thus both $(V,c,d)$ and $(W,c,d)$
occur. Both are weak, since they lie across the two high--low sides
of $(V,W,c)$, so $d$ is low. The same argument applies at $b$. Starting
from any such pair of weak triangles, this procedure accounts for
every side of the pair and both strong triangles whenever they occur.
It only produces new pairs with the same high vertices $V,W$.
Connectedness of the dual graph therefore shows that $V,W$ are the
only high vertices.

Every triangle now contains $V$ or $W$. Every edge with two low
ends occurs in a pair of weak triangles, one at each of $V,W$.
Consequently the two links have exactly the same edges with low
ends. If $V,W$ are nonadjacent, their common link is a cycle. Each edge of
the cycle supports a triangle at each apex. The complex is the suspension
of this cycle. The dual polytope is the ordinary $f$-gonal prism. If the apices are adjacent, deleting $W$ from the link of
$V$ gives a path on $f-1$ vertices. Each path edge supports a triangle
at each apex, and the two endpoints give the two triangles containing
$VW$. In both cases the apices have the same valence and the description
determines all incidences.

For $b=1,2,3$ the following exchange polynomials, in the order $x,y,z$,
give the two cases with $f=5,6,8$, respectively.
\[
 \begin{array}{c|ccc}
 &f^1&f^2&f^3\\\hline
 V,W\text{ nonadjacent}&11+13y+17z&2+z&2+y^b\\
 V,W\text{ adjacent}&2+z&2+z&2+y^b
 \end{array}
\]
Their closure is checked in Section~\ref{sec:realisation}. The counts
and the presence or absence of triangular facets distinguish the six
types.
\end{proof}

%% file: sections/05-polygons.tex
\section{Bounds and mutation rules for Newton polygons}\label{sec:polygons}
We now consider finite patterns in which \emph{every} seed is strong.
Since all exchange polynomials are nonconstant, we may work over
the field of fractions $K$ by Proposition~\ref{prop:ufd}.
All bounds in this section apply at any seed of such a pattern.
For distinct $i,j,k$, write $P^i$ in coordinates $(x_j,x_k)$, specifying
the order whenever necessary. We include line segments among polygons.
Both coordinate minima are zero by (LP1).

\begin{figure}[!ht]
\centering
\input{figures/newton-polygons}
\caption{The Newton polygons $P^1$, $P^2$, and $P^3$ for a seed over
$\Q$ with cluster $\{x,y,z\}$. Filled dots mark the supports. The open
circle in $P^2$ marks the missing monomial $xz$.}
\label{fig:newton}
\end{figure}
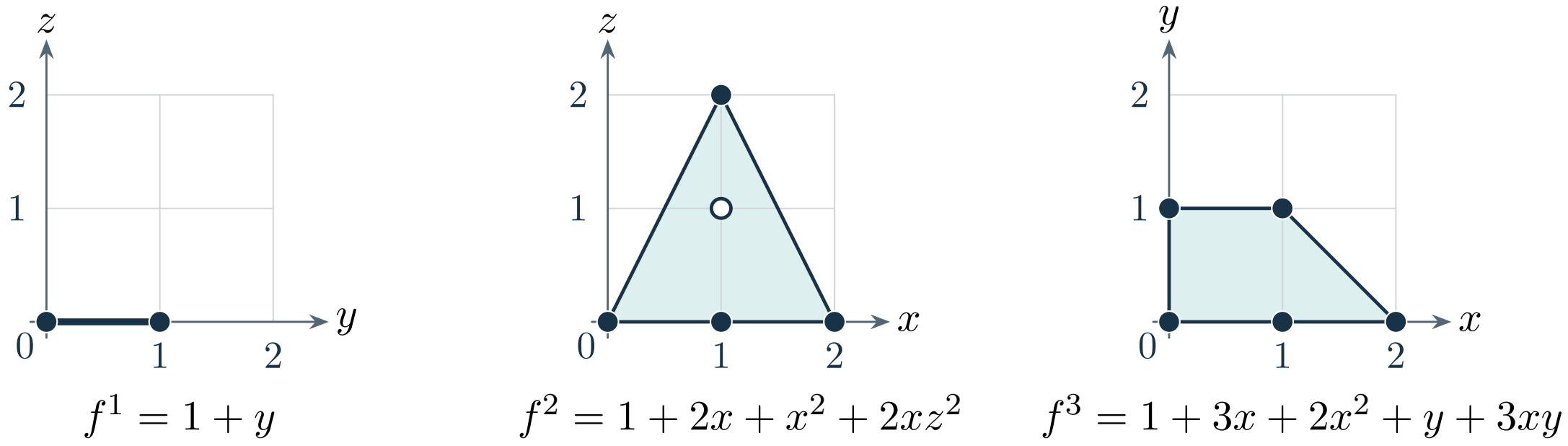

\subsection{Bounds on the degrees of exchange polynomials}
If $d_{ij}d_{ji}>0$, both degrees are at most three. There is no such
bound from this pair when just one degree is positive.

\begin{lem}\label{lem:grid}
If $d_{ij}>0$ and $d_{ji}=0$, write
\[
 f^i=\sum_{p=0}^a b_p(x_k)x_j^p,\qquad f^j=Q(x_k),
 \qquad b=\deg Q,\quad c=d_{ki},\quad e=d_{ik},
\]
where $a=d_{ij}$. Then $a,b,c\ge1$ and
\begin{equation}\label{eq:abc}
 abc\le3+ec\le6 .
\end{equation}
Each $P^i$ is contained in $[0,6]\times[0,3]$ or its transpose.
\end{lem}
\begin{proof}
The return path from $j$ to $i$ must go through $k$, so $b,c>0$.
We have $ec\le3$. Since $f^i$ involves $x_j$, we have $e_{ji}=0$.
Also $e_{jk}=0$, since $Q(0)$ is a unit. Hence $\hf j=Q$. On mutating $j$ we substitute $Q/y_j$ for $x_j$
and clear the denominator. Before cancellation we obtain
\[
 \sum_{p=0}^a b_p(x_k) Q(x_k)^p y_j^{a-p}.
\]
Every power of $Q$ removed from this polynomial divides the
coefficient $b_0$ of $y_j^a$. Its degree is therefore at most $e$. No coordinate factor in $x_k$ is introduced
since $Q(0)\ne0$. The last slice gives
$d_{ik}(S_j)\ge ab-e$. In $f^k$ the substitution,
if required, is by $Q(0)/y_j$. It leaves the degree $c$ in $x_i$
unchanged. Hence $c(ab-e)\le3$.

This bounds each individual degree by six. If both degrees in one row
exceeded three, both reverse degrees would be zero, leaving an empty
column.
\end{proof}

\begin{lem}\label{lem:powers}
The following list contains every possible choice of the exponents
in \eqref{eq:hat}.
\begin{enumerate}
\item If $d_{ji}>0$, then $e_{ij}=0$.
\item If $d_{ij}=d_{ji}=0$, the pair $(e_{ij},e_{ji})$ is $(0,0)$ or
$(1,1)$. The second case requires $d_{ik}=d_{jk}$ and occurs precisely
when $f^i\sim_K f^j$.
\item In the notation of Lemma~\ref{lem:grid}, $0\le e_{ij}\le6$.
In fact, writing $(p,q)$ for points of $P^i$, one has
\begin{equation}\label{eq:fast}
 be_{ij}\le e,\qquad
 c\left(\max_{(p,q)\in P^i}(bp+q)-be_{ij}\right)\le3.
\end{equation}
\end{enumerate}
\end{lem}
\begin{proof}
The first assertion follows from \eqref{eq:order}. In the second case
both exchange polynomials are irreducible polynomials in $x_k$ alone, so the order of
one in the other is either zero or one. In the last case the order of
$Q$ in $b_0$ gives the first inequality of \eqref{eq:fast}, whence
$e_{ij}\le6$. Precisely $Q^{e_{ij}}$ is removed in the mutation in
Lemma~\ref{lem:grid}, by \eqref{eq:order}. The maximum in
\eqref{eq:fast} is the degree before division. This proves the second
inequality.
\end{proof}

\subsection{Newton polygons under mutation}
A labelled \emph{state} records, for each $i$, the Newton polygon
$P^i$ and the two exponents $e_{ij},e_{ik}$. We call this triple
$(P^i,e_{ij},e_{ik})$ the \emph{row} at $i$, with the two coordinates
of $P^i$ in the order $(x_j,x_k)$. Thus a state has three rows. It does not specify
the coefficients, or even which nonvertex lattice points belong to a
support. We next describe a finite relation on states containing all
actual mutations.

\begin{prop}\label{prop:slices}
Mutate at $i$ and suppose $D=d_{ji}>0$. For each real $p\in[0,D]$,
write $[a(p),b(p)]=\{q\in\R:(p,q)\in P^j\}$ for the vertical section
of $P^j$ in coordinates $(x_i,x_k)$. Let $l$ and $u$ be the least and
greatest exponents of $x_k$ in $Z$ from \eqref{eq:sub}, and put
\[
 L=\min_{0\le p\le D}(a(p)+pl),\qquad
 U=\max_{0\le p\le D}(b(p)+pu).
\]
Write $H=d_{jk}(S_i)$. In coordinates $(y_i,x_k)$, the vertical section
of $\Newt(f_i^j)$ at $D-p$ is
\begin{equation}\label{eq:section}
 [\,a(p)+pl-L,\ b(p)+pu-U+H\,].
\end{equation}
Here $0\le H\le6$ and $C=U-L-H\ge0$. If $l=u$, then $C=0$.
If $d_{ij}=0$, then $C=e_{ji}(u-l)$.
\end{prop}
\begin{proof}
By Lemma~\ref{lem:powers}, $e_{ij}=0$, so $Z=x_k^{-e_{ik}}f^i|_{x_j=0}$.
Thus $l$ and $u$ are the endpoints of the section of $P^i$ at $0$
in coordinates $(x_j,x_k)$, each shifted by $-e_{ik}$.

\emph{Substitution and cancellation.}
Expanding $f^j$ and substituting as in \eqref{eq:sub} gives
\[
 f^j=\sum_{r=0}^D c_r(x_k)x_i^r,\qquad
 y_i^D G=\sum_{r=0}^D c_r(x_k)Z^r y_i^{D-r}.
\]
Let $R$ be the product of the factors cancelled in mutation, counted
with multiplicity. Since $Z$ involves only $x_k$ and $x_k$ is a
Laurent unit, we may take $R\in K[x_k]$ with $R(0)\ne0$.
The powers of $y_i$ are distinct, so $R$ divides each $c_rZ^r$.
If $\alpha_r,\beta_r$ are the least and greatest exponents in a
nonzero $c_r$, those in $c_rZ^r/R$ are $\alpha_r+rl$ and
$\beta_r+ru-\deg R$. Indeed, both extrema add under multiplication,
and the least exponent in $R$ is zero.

\emph{Passing to the convex hull.}
The polygon $P^j$ is the convex hull of the segments
$\{r\}\times[\alpha_r,\beta_r]$ with $c_r\ne0$. Fix $p$ and consider
all weights $\lambda_r\ge0$ with $\sum_r\lambda_r=1$ and
$\sum_r r\lambda_r=p$. Then $a(p)$ is the minimum of
$\sum_r\lambda_r\alpha_r$ and $b(p)$ is the maximum of
$\sum_r\lambda_r\beta_r$ over these weights. Exactly these weights
give first coordinate $\sum_r(D-r)\lambda_r=D-p$ in
$\Newt(y_i^D G/R)$. For each choice, the lower sum changes by
$l\sum_r r\lambda_r=pl$ and the upper sum by $pu-\deg R$. Thus the
section at $D-p$ is $[a(p)+pl,b(p)+pu-\deg R]$, even if no term of
$f^j$ has $x_i$-exponent $p$.

\emph{Normalisation.}
Since $c_D\ne0$, the minimum exponent of $y_i$ is already zero.
The least and greatest exponents of $x_k$ are $L$ and $U-\deg R$.
Multiplying by $x_k^{-L}$ subtracts $L$ from both endpoints and gives
$f_i^j$ up to a unit of $K$. Thus $H=U-\deg R-L$, proving
\eqref{eq:section} and giving $C=\deg R\ge0$. Lemma~\ref{lem:grid} bounds $H$.

If $l=u$, then $Z$ is a Laurent unit, so $C=0$. If $d_{ij}=0$,
then $Z=x_k^{-e_{ik}}f^i$ with $f^i$ irreducible in $K[x_k]$
of degree $u-l$. The only prime that can be cancelled is $f^i$,
whose multiplicity in $y_i^D G$ is
$\min_{r:c_r\ne0}(r+\ord_{f^i}(c_r))=e_{ji}$ by \eqref{eq:order}.
Hence $C=e_{ji}(u-l)$.
\end{proof}

\begin{example}\label{ex:missing}
Consider the seed in Figure~\ref{fig:newton}, with exchange polynomials
\[
 f^1=1+y,\quad f^2=(1+x)^2+2xz^2,\quad
 f^3=(1+x)(1+2x)+(1+3x)y.
\]
Here $\hf3=f^3/x$. Upon mutation at $z$, the two slices of
$f^2$ acquire a common factor $(1+x)^2$. Adding a nonzero term
$\lambda xz$ to $f^2$ leaves its Newton polygon unchanged but contributes
a slice divisible by $1+x$ only once. This changes $C$ from two to one.
For irreducibility, reverse the second exchange polynomial in $z$.
The result is $(1+x)^2z^2+\lambda xz+2x$, which is primitive in $z$
and Eisenstein at $x$. The seed with the
missing term occurs in component 552 of the calculation below.
\end{example}

\subsection{Enumerating the possible mutations of states}\label{sec:relation}
Let $\mathcal S$ be the set of states obtained as follows. Take all
ordered triples of nontrivial lattice polygons meeting both coordinate
axes in the rectangles of Lemma~\ref{lem:grid}. We impose a strong degree
matrix and $d_{ij}d_{ji}\le3$. Attach the exponents of
Lemma~\ref{lem:powers}, allowing both choices in (2) when the degrees
agree. In case (3), take all nonnegative integers satisfying both
inequalities in \eqref{eq:fast}. The state determines the three link
lengths by Lemma~\ref{lem:cycles}.

For mutation at $i$, let $j,k$ be the two other labels. Write
$\mathcal P_{ij}(s)$ for the possible new polygons in row $j$ of
state $s$, in coordinates $(y_i,x_k)$. If $d_{ji}=0$, the only
choice is the original polygon. Otherwise, for each height $H$
allowed by Proposition~\ref{prop:slices}, take all lattice points
in the sections \eqref{eq:section}. Discard the choice unless the
two extreme columns are nonempty and the least and greatest
ordinates are $0$ and $H$. Define $\mathcal P_{ik}(s)$ similarly.

Algorithm~\ref{alg:relation} constructs the sets $E_i(s)$ of possible
neighbours. Write $h(P)$ for the height of $P$. By Lemma~\ref{lem:cycles},
the two new heights must have product less than four. If both lists
are nonempty, it suffices to test the two least heights to decide
whether any such pair exists.

\begin{algorithm}[H]
\caption{Possible mutations of states}\label{alg:relation}
\begin{pseudocode}
\ForAll{$s\in\mathcal S$ and $i\in\{1,2,3\}$}
  \State $X\gets\mathcal P_{ij}(s)$ and $Y\gets\mathcal P_{ik}(s)$
  \If{no pair $(P,Q)\in X\times Y$ satisfies $h(P)h(Q)<4$}
    \State Mark $s$ for deletion
  \EndIf
\EndFor
\State Remove all marked states from $\mathcal S$
\ForAll{$s\in\mathcal S$ and $i\in\{1,2,3\}$}
  \State $A_i(s)\gets\varnothing$
  \ForAll{$(P,Q)\in\mathcal P_{ij}(s)\times\mathcal P_{ik}(s)$ with $h(P)h(Q)<4$}
    \State Add to $A_i(s)$ all $t\in\mathcal S$ with row $i$ as in $s$ and polygons $P,Q$ at $j,k$
  \EndFor
\EndFor
\State $E_i(s)\gets\{t\in A_i(s):s\in A_i(t)\}$ for all $s,i$
\State \Return $(\mathcal S,E)$
\end{pseudocode}
\end{algorithm}

We keep the whole row at $i$ and impose no further conditions on
the exponents at $j$ and $k$. The final intersection with the reverse
relation keeps only edges allowed in both directions at the same label.
Proposition~\ref{prop:slices} therefore ensures that every actual
transition in an all-strong finite pattern survives in both
directions. In particular we have made no
assumption that the possible amounts of cancellation in different rows,
or at successive mutations, can be achieved simultaneously.

%% file: figures/newton-polygons.tex
\begin{tikzpicture}[x=1.04cm,y=1.04cm,line cap=round,line join=round,
                    every node/.style={font=\small,inner sep=1.5pt}]
\input{figures/prism-style}
\tikzset{
  axis/.style={draw=ink!75,line width=.55pt,-{Stealth[length=1.8mm,width=1.35mm]}},
  support/.style={point,minimum size=5.6pt},
  tick/.style={font=\footnotesize,text=ink}
}
\newcommand{\exponentaxes}[2]{%
  \foreach \t in {1,2}{
    \draw[ink!20,line width=.38pt] (\t,0)--(\t,2) (0,\t)--(2,\t);
    \node[tick,below=4pt] at (\t,0) {$\t$};
    \node[tick,left=3.5pt] at (0,\t) {$\t$};
  }
  \node[tick,below left=2pt] at (0,0) {$0$};
  \draw[axis] (-.14,0)--(2.49,0) node[right] {$#1$};
  \draw[axis] (0,-.14)--(0,2.49) node[above] {$#2$};
}
\path (-1.50,0) (13.74,0);
\begin{scope}
  \exponentaxes{y}{z}
  \draw[ink,line width=1.8pt] (0,0)--(1,0);
  \foreach \p in {(0,0),(1,0)} \node[support] at \p {};
  \node[anchor=base] at (1.17,-.95) {$f^1=1+y$};
\end{scope}
\begin{scope}[shift={(4.95,0)}]
  \fill[sea] (0,0)--(2,0)--(1,2)--cycle;
  \exponentaxes{x}{z}
  \draw[rim] (0,0)--(2,0)--(1,2)--cycle;
  \foreach \p in {(0,0),(1,0),(2,0),(1,2)} \node[support] at \p {};
  \draw[ink,fill=white,line width=.9pt] (1,1) circle[radius=2.55pt];
  \node[anchor=base] at (1.17,-.95) {$f^2=1+2x+x^2+2xz^2$};
\end{scope}
\begin{scope}[shift={(9.90,0)}]
  \fill[sea] (0,0)--(2,0)--(1,1)--(0,1)--cycle;
  \exponentaxes{x}{y}
  \draw[rim] (0,0)--(2,0)--(1,1)--(0,1)--cycle;
  \foreach \p in {(0,0),(1,0),(2,0),(0,1),(1,1)} \node[support] at \p {};
  \node[anchor=base] at (1.17,-.95) {$f^3=1+3x+2x^2+y+3xy$};
\end{scope}
\end{tikzpicture}

%% file: sections/06-cycles.tex
\section{Rank two cycles and the mutation of states}\label{sec:cycles}

There are two uses of the rank two classification in our enumeration.
The first bounds the degrees of the exchange polynomials. The second imposes a condition on an
entire neighbourhood of a seed. In this section we describe the latter precisely,
including the relabellings when the length of a cycle is odd.

\subsection{The rank two cycle test}
Use the cyclic order $1,2,3$, with subscripts read modulo three.
Let $\tau_k$ interchange the two labels other than $k$. This acts
on rows and on their coordinate labels. Write $s\xrightarrow{i}t$
if mutation at $i$ is allowed from state $s$ to state $t$.

\begin{defn}\label{def:word}
A \emph{cycle word at $k$} based at $s$ is a sequence
$W=(s_0,\ldots,s_{f-1})$, where $s_0=s$, $f=\ell_k(s)$, and
\begin{equation}\label{eq:word}
 s_r\xrightarrow{k+1}\tau_k s_{r+1}
 \qquad(r\in\Z/f\Z).
\end{equation}
We write $\mathcal W_k(s)$ for the set of such words. In the original
labelling the forward neighbour is $\tau_k s_1$, and the backward
neighbour is $\tau_k s_{-1}$.
\end{defn}

At each step of \eqref{eq:word}, we mutate at the current label $k+1$
and then interchange $k+1$ and $k+2$. In the original labelling,
the mutations therefore alternate between $k+1$ and $k+2$.
By Lemma~\ref{lem:cycles}, after $f$ alternating mutations the moving
labels are interchanged if $f$ is odd and unchanged if $f$ is even.
This is precisely the permutation $\tau_k^f$, so the $f$ relabellings
restore the original order. We require a return to $s$ after $f$
steps, even if some states repeat earlier.

In a finite pattern, a mutation at $i$ lies on two rank two cycles,
one fixing $j=i+1$ and the other fixing $k=i+2$. Since $i=j-1=k+1$
modulo three, this mutation takes us backwards around the first cycle
and forwards around the second. The \emph{cycle test} therefore keeps
an edge $s\xrightarrow{i}t$ precisely when $t$ is the backward neighbour
in some word at $j$ and the forward neighbour in some word at $k$,
both based at $s$. Before testing the edges, we repeatedly remove
states that have no neighbour in some direction, together with their
incident edges. We apply the test to all remaining edges simultaneously
and repeat both steps until nothing changes. The process terminates
since each change removes a state or an edge from a finite set.

\subsection{Decorated states and their mutations}
For every surviving state $s$, choose a cycle word $W_k$ at each $k$.
Require them to agree at the three immediate neighbours, that is,
\begin{equation}\label{eq:consistency}
 \tau_j W_j(-1)=\tau_k W_k(1)
 \qquad(j=i+1,\ k=i+2,\ i=1,2,3).
\end{equation}
Here $W_k(r)$ denotes entry $r$ of the word. We call a triple
$\sigma=(W_1,W_2,W_3)$ satisfying \eqref{eq:consistency} a
\emph{decorated state}. Under a transposition $\pi$ of the labels, the
new word at $\pi(k)$ has entry $\pi W_k(-r)$ at $r$, since the
cyclic order of the labels has been reversed.

Join $\sigma$ by an edge at $i$ to a decorated state
$\sigma'=(W'_1,W'_2,W'_3)$ when the two shared words
agree as follows, with $j,k$ as above:
\begin{equation}\label{eq:reroot}
 W'_j(r)=\tau_j W_j(-1-r),\qquad
 W'_k(r)=\tau_k W_k(1-r).
\end{equation}
The indices on each side are read in the corresponding word. The third
word at the new state is unrestricted, subject to the definition of a
decorated state. We apply the same deletion and cycle tests to this new
relation, using words of decorated states for the tests.

\begin{example}\label{ex:pentagon-word}
Suppose the word at $k$ is $(s,a,b,c,d)$ and write $\tau=\tau_k$.
On moving forward one step along this
pentagon, the word at the new base, in ordinary labels, must be
\[
 (\tau a,\ \tau s,\ \tau d,\ \tau c,\ \tau b).
\]
The first step of this new word takes us back across the edge just
crossed. Omitting the reversal would test the wrong neighbour.
\end{example}

\begin{lem}\label{lem:safe}
Every labelled cluster of a finite all-strong pattern determines a
surviving decorated state. Every mutation and every permutation of the
labels is respected by this assignment.
\end{lem}
\begin{proof}
The actual states and mutations survive the initial relation by
Section~\ref{sec:relation}. If they are present before an application
of the tests, their actual alternating cycles witness both requirements
at each edge. Also each direction has an actual neighbour. Induction
proves survival to stability.

For the label calculation, use actual ordered clusters $C$ up to
association. Write $s(C)$ for the underlying state and let
$R_k=\tau_k\circ\mu_{k+1}$. Then $W_k(r)=s(R_k^r C)$.
Lemma~\ref{lem:cycles} gives $R_k^{\ell_k}C=C$, including for odd
length. Since transpositions conjugate mutations by permuting their
labels,
\[
 R_k^{-1}=\tau_k\circ\mu_{k-1},\qquad
 \tau_k R_k\tau_k=R_k^{-1}.
\]
For $j=i+1$, $k=i+2$ the neighbour $C'=\mu_i C$ is both
$\tau_j R_j^{-1}C$ and $\tau_k R_k C$. This proves
\eqref{eq:consistency}. More generally,
\[
 R_j^r C'=\tau_j R_j^{-1-r} C,\qquad
 R_k^r C'=\tau_k R_k^{1-r} C.
\]
Taking states gives \eqref{eq:reroot}. Similarly,
$\pi R_k\pi^{-1}=R_{\pi(k)}^{-1}$ for any transposition $\pi$,
which proves the permutation rule.
The survival argument now applies a second time.
\end{proof}

\begin{prop}[Finite calculation I]\label{prop:det}
The final relation has exactly $68\,332$ surviving states
and exactly one successor in each direction at every element. There are $567$
orbits under mutation and relabelling.
\end{prop}
\begin{proof}
We first apply Algorithm~\ref{alg:cycles} to the pair $(\mathcal S,E)$
returned by Algorithm~\ref{alg:relation}. Here $E_i(s)$ is the set of
neighbours of $s$ in direction $i$. In each round, we keep a copy $F$
of the relation, so that all updates are simultaneous. We list
$\mathcal W_k(s)$ by extending \eqref{eq:word} in all possible ways,
including the closing edge.

\begin{algorithm}[H]
\caption{The rank two cycle test}\label{alg:cycles}
\begin{pseudocode}
\Repeat
  \While{there is a state $s\in\mathcal S$ with $E_i(s)=\varnothing$ for some $i$}
    \State Remove $s$ from $\mathcal S$ and restrict $E$ to the remaining states
  \EndWhile
  \State $F\gets E$\phantomsection\label{line:states}
  \ForAll{$s\in\mathcal S$}
    \State List $\mathcal W_1(s)$, $\mathcal W_2(s)$, and $\mathcal W_3(s)$ using $F$
    \For{$i=1,2,3$}
      \State $(j,k)\gets(i+1,i+2)$ modulo three
      \State $E_i(s)\gets\{\tau_j W(-1):W\in\mathcal W_j(s)\}
             \cap\{\tau_k W(1):W\in\mathcal W_k(s)\}$\phantomsection\label{line:intersection}
    \EndFor
  \EndFor
\Until{$E=F$}\phantomsection\label{line:edges}
\State \Return $(\mathcal S,E)$
\end{pseudocode}
\end{algorithm}

The computation checks involutivity of the transpositions, their group
relations, equivariance of the neighbour sets, symmetry of each
edge relation, and invariance of both incident lengths along each edge.
In particular, both sets in line~\ref{line:intersection} are subsets
of $F_i(s)$.
After the first call, we enumerate the
Cartesian products of the three word lists, filtering by
\eqref{eq:consistency}. For each $i$, indexing the resulting triples
by their pair of words at $j,k$ gives all matches in \eqref{eq:reroot}.
We apply Algorithm~\ref{alg:cycles} again to the resulting decorated states and edges.

\begin{table}[htbp]
\centering\small
\begin{tabular}{lrr}
\toprule
Stage & States & Directed edges\\
\midrule
First call, after cycle test 1 &50\,638&175\,599\\
After cycle test 2 &48\,442&172\,374\\
After cycle test 3 &48\,406&172\,194\\
After cycle test 4 &48\,382&172\,158\\
At stability &48\,382&172\,158\\
\midrule
Decorated states before second call &71\,332&218\,637\\
Second call, after cycle test 1 &68\,332&204\,996\\
At stability &68\,332&204\,996\\
\bottomrule
\end{tabular}
\caption{The two calls to Algorithm~\ref{alg:cycles}. In each round we count
states at line~\ref{line:states} and directed edges at
line~\ref{line:edges}.}\label{tab:cycles}
\end{table}

Table~\ref{tab:cycles} gives the counts. At stability, every state
has a neighbour in each of the three directions.
Since $204\,996=3\cdot68\,332$, each such neighbour is unique.
The program also checks this separately for every state and label.
We form an undirected graph by adjoining the three transpositions
to the mutation edges. The connected components computed in SageMath
are precisely the $567$ orbits.
\end{proof}

From now on a \emph{component} means one of these orbits. It is essential
to include relabellings. An ordered state may even be fixed by a
nontrivial permutation.

%% file: sections/07-count.tex
\section{Recovering the cluster complex from a component}\label{sec:count}
A component records the allowed mutations and relabellings. It does
not yet tell us how many clusters there are, since different labelled
clusters can have the same decorated state. We first calculate this
multiplicity. We then show that any two finite patterns giving the
same component have isomorphic cluster complexes.

\subsection{Counting clusters using Euler's formula}
Let $\Omega$ be a component. Put $s=|\Omega|$, and define
\begin{equation}\label{eq:defect}
 D(\Omega)=\sum_{\sigma\in\Omega}
 \left(\frac{120}{\ell_3(\sigma)}-20\right).
\end{equation}
The index $3$ can be replaced by any fixed label, since relabelling
permutes $\Omega$. The factor $120$ clears the denominators for
all five link lengths. We call $\Omega$ \emph{positive} if $D(\Omega)>0$.

\begin{prop}\label{prop:fibre}
Let a finite all-strong pattern with $N$ clusters have a labelled
cluster mapping to $\Omega$. Then $D(\Omega)>0$. Each state of
$\Omega$ has the same number $m$ of preimages among the labelled
clusters, where
\begin{equation}\label{eq:size}
 m=\frac{480}{D(\Omega)}, \qquad N=\frac{80s}{D(\Omega)} .
\end{equation}
\end{prop}
\begin{proof}
Any two labelled clusters are related by mutations and relabellings.
By Lemma~\ref{lem:safe} their images lie in one component. Conversely,
each path from an image state can be followed from any labelled
cluster above it. At each step Proposition~\ref{prop:det} forces the
image of the next cluster. Thus the image is all of $\Omega$.
Each mutation or transposition is its own inverse, so it maps one
fibre bijectively to the next. Write $m$ for their common size.
Each cluster has six labellings, giving $6N=ms$ even when a state
is fixed by a transposition.

To count vertices of the triangulated sphere, fix label $3$. A vertex
of valence $f$ occurs in $f$ triangles. In each triangle there are
two ways to label the other two vertices. Giving each labelled
triangle weight $1/(2\ell_3)$ therefore counts each vertex once.
There are $3N/2$ edges and $N$ triangles. Euler's formula gives
\[
 2=\sum_{\sigma\in\Omega}\frac{m}{2\ell_3(\sigma)}
       -\frac{ms}{4}+\frac{ms}{6}
   =\frac{mD(\Omega)}{240}.
\]
This proves positivity and both formulae.
\end{proof}

\begin{example}\label{ex:component-552}
Component $552$ has six decorated states. In two of
them $\ell_3=4$, and in the other four $\ell_3=6$. Thus $D=20$,
$m=24$, and $N=24$. Counting states alone would miss the factor
of $24$ in the number of labelled clusters.
\end{example}

\subsection{Uniqueness of the cluster complex}
\begin{lem}\label{lem:development}
Two finite all-strong patterns giving the same component have
isomorphic cluster complexes.
\end{lem}
\begin{proof}
Choose a decorated state $\sigma$ in the component. In each pattern
take a labelled cluster over $\sigma$, which exists by
Proposition~\ref{prop:fibre}. Use that cluster as the initial cluster
for the leading exponents in Lemma~\ref{lem:leading}. Both initial
triples of vectors are now the standard basis of $\Z^3$.

Follow the same sequence of mutations and transpositions in both
patterns. At every step, the decorated states agree by
Proposition~\ref{prop:det}. A transposition permutes the vectors, and
a mutation updates them by \eqref{eq:leading}, using only the current
vectors, Newton polygons, and exponents $e_{ij}$. By induction, the
ordered triples of vectors agree at the end of every sequence.

Every labelled cluster is reached in this way. By the homeomorphism
in the proof of Theorem~\ref{thm:sphere}, distinct variable classes
give distinct rays. Consequently the common set of vector triples
identifies the vertices of the two complexes and their triangles.
\end{proof}

\subsection{The upper bound of 90 clusters}
\begin{prop}[Finite calculation II]\label{prop:upper}
Of the $567$ components, $559$ are positive and eight have $D=0$.
The positive components contain $67\,708$ decorated states.
The only values of $N$ in \eqref{eq:size} exceeding $72$ are as follows.
\[
\begin{array}{c|rrrr}
 \text{Component}&s&D&m&N\\\hline
 171&258&240&2&86\\
 439&270&240&2&90\\
 545&270&240&2&90
\end{array}
\]
\end{prop}
\begin{proof}
For each component found in Proposition~\ref{prop:det}, the summands
in \eqref{eq:defect} are $20$, $10$, $4$, $0$, and $-5$ for link
lengths $3$, $4$, $5$, $6$, and $8$, respectively. Summing over all
three labels must give $3D$ by relabelling. The instruction
\textbf{check} stops the calculation if the stated condition fails.

\begin{algorithm}[H]
\caption{Counting clusters in positive components}\label{alg:counts}
\begin{pseudocode}
\State $n\gets 0$ \Comment{Number of states in positive components}
\ForAll{components $\Omega$}
  \State $s\gets|\Omega|$
  \State $D\gets\sum_{\sigma\in\Omega}(120/\ell_3(\sigma)-20)$
  \CheckThat $D\ge0$ and $\sum_{\sigma\in\Omega}\sum_{k=1}^3(120/\ell_k(\sigma)-20)=3D$
  \If{$D=0$}
    \State List $\Omega$ among the components with $D=0$
  \Else
    \CheckThat $D\mid480$ and $D\mid80s$
    \State $(m,N)\gets(480/D,80s/D)$
    \State $n\gets n+s$
    \If{$N>72$}
      \State Record $(\Omega,s,D,m,N)$ for the table in Proposition~\ref{prop:upper}
    \EndIf
  \EndIf
\EndFor
\end{pseudocode}
\end{algorithm}

Algorithm~\ref{alg:counts} gives $D=0$ precisely for components
$521$--$524$, $554$--$556$, and $558$, which contain $624$ states
in total. The other $559$ components are positive, with $n=67\,708$.
\end{proof}

At this point, $90$ is an upper bound. Even for a positive component
we have yet to show that the cancellations allowed at its different
states can be realised by a single choice of coefficients.

%% file: sections/08-realisation.tex
\section{Realising the positive components}\label{sec:realisation}
We now start again with explicit seeds. We must show that each
proposed mutation class closes, and that the resulting examples cover
the positive components. The first assertion must be proved before
we can use the sphere conclusion of Theorem~\ref{thm:sphere}. In particular, equality of leading
exponents alone cannot justify identifying two cluster variables at
this stage.

\subsection{A criterion for finite type}
Consider a finite simplicial triangulation $T$ of the sphere with
distinct vector labels on its vertices. Write $\Gamma$ for its dual
graph, so a vertex of $\Gamma$ is a triangle of $T$. A side of a
triangle prescribes a mutation of its opposite vertex. Start with a seed
on one triangle, and choose a spanning tree of $\Gamma$. Assign a
seed to each triangle by following the unique tree path from the
initial triangle. At each mutation, match the two retained variables
with the two vertices on the common side. Compute leading exponents
in the initial cluster throughout.

\newpage
\begin{lem}[Closure criterion]\label{lem:closure}
Suppose the following conditions hold:
\begin{enumerate}
\item At each triangle, the vectors of the three variables obtained along
the tree, calculated in the initial coordinates, are precisely their
labels, in the prescribed order.
\item For each corner of each triangle, the prescribed link size equals
the rank two length calculated at its actual seed.
\end{enumerate}
Mark the tree edges. Whenever all but one edge of a face of $\Gamma$
have been marked, mark the remaining edge. If this marks all edges,
the initial seed is of finite type and its cluster complex is $T$.
\end{lem}
\begin{proof}
A marked edge is to stand for an actual mutation up to seed equivalence,
with the two common variables associated in the prescribed matching.
This holds on the tree by construction.

Suppose the face corresponds to a vertex $v$ of $T$ of valence $f$.
Write the successive triangles around $v$ as
$T_r=\{v,b_r,b_{r+1}\}$, with $r$ read modulo $f$, and suppose
the missing step goes from $T_{f-1}$ to $T_0$.
The $f-1$ marked edges give a walk with a common actual variable at
$v$, up to coefficient units. At each intermediate triangle, the
incoming and outgoing sides are distinct and both contain $v$.
Thus the walk alternates in the other two directions. By
Lemma~\ref{lem:cycles}, the last step must return to the initial cluster
of this walk. The return has the
required matching. In the first step, the variable at $b_1$ is
retained. The returning edge of the rank two polygon therefore
retains the variable originally at $b_0$. On $T_{f-1}$, the last step
replaces the variable at $b_{f-1}$ and retains the one at $b_f=b_0$.
Hence it identifies the correct occurrence of $b_0$ even for odd $f$. Thus the two sides agree on
both retained variables, and Lemma~\ref{lem:rigid} identifies the seed.
This proves the assertion for the new edge, without using a prior
finiteness assumption.

After all edges are marked, all mutations have been accounted for.
Distinct vertices give nonassociated variables by their leading vectors.
All occurrences of a given vertex are associated by walking around its
connected link. Here we only use the implication that associated
variables have equal leading vectors. The calculation along the tree by
\eqref{eq:leading} requires no finiteness assumption. Consequently,
the triangles are distinct cluster classes
and form the entire pattern. Apply Lemma~\ref{lem:rigid}.
\end{proof}

\begin{remark}
For a sphere, any spanning tree of $\Gamma$ suffices. The edges of
$T$ dual to the unmarked edges form a spanning tree of the one-skeleton
of $T$. Indeed, a cycle of such edges would separate the sphere and
disconnect the chosen tree of $\Gamma$. Euler's formula gives the
required number of edges. Removing leaves is exactly the marking
procedure. We check completion explicitly.
\end{remark}

\subsection{Irreducibility certificates}
A useful feature of the examples is that all the required irreducibility
checks can be made using small finite fields.

\begin{lem}\label{lem:line}
Let $h\in\Z[X,Y]$ have total degree $n>0$. Suppose there are a prime
$p$ and $a,b\in\mathbb F_p$ such that the reduction
$h(t,at+b)\bmod p$ has degree $n$ and is irreducible in $\mathbb F_p[t]$.
Then $h$ is irreducible over $\Q$.
\end{lem}
\begin{proof}
A factorisation over $\Q$ into two positive-degree factors can be
taken over $\Z$ by Gauss's lemma. Neither degree can increase on
restriction and reduction. Their sum is still $n$, so both factors
retain their positive degrees, a contradiction.
\end{proof}

In SageMath, we test the resulting univariate polynomial for
irreducibility over $\mathbb F_p$. To check a certificate by hand for a
polynomial $h_0$ of degree $n$, it suffices to verify
\[
 \gcd(h_0,t^{p^r}-t)=1\qquad(1\le r\le\lfloor n/2\rfloor).
\]
Indeed, any proper factorisation has an irreducible factor of degree
$r\le n/2$, and its residue field has $p^r$ elements. The powers can be
computed by repeated powering modulo $h_0$. These finite fields enter
only the proof of irreducibility over $\Q$.

\begin{example}\label{ex:certificates}
For the seed realising component $545$, take the coordinate orders
$(y,z)$, $(z,x)$, and $(x,y)$.
The certificates $(3,0,0)$, $(2,1,0)$, and $(7,0,2)$ give
\[
 1+2t \pmod 3,\qquad 1+t+t^2 \pmod 2,\qquad
 5+2t+2t^3 \pmod 7.
\]
The last two polynomials have no roots in their respective fields.
\end{example}

\subsection{Testing isomorphism of cluster complexes}
We compare two cluster complexes by forming a bipartite graph for
each. Its two parts consist of the clusters and the variable classes.
Join a cluster to each of its three members. An isomorphism preserving
the two parts recovers exactly an isomorphism of cluster complexes,
since every simplex is a subset of a cluster. Conversely, every
isomorphism of complexes gives such a graph isomorphism. We compute
a canonical labelling in SageMath with the two parts distinguished.
The code consists of the two part sizes and the full adjacency string
of the canonically labelled graph.

\begin{example}\label{ex:facet-counts}
Facet counts alone do not determine the combinatorial type.
The polytopes $\mathrm{S023}$ and $\mathrm{S029}$ both have $18$ vertices,
four squares, four pentagons, and three hexagons. In $\mathrm{S023}$ there are six
vertices incident with one facet of each size. In $\mathrm{S029}$
there are twelve.
\end{example}

\subsection{Explicit realisations of the positive components}
We use $559$ seeds for the all-strong case and eight for
Proposition~\ref{prop:weak}. The latter
include the six displayed examples and the two triples
$(2+z^a,2+z^a,2+y)$ for $a=2,3$. To find examples, it is useful to
prescribe common factors in the restrictions of exchange polynomials
to coordinate axes. We take primitive integer representatives for the
exchange polynomials. By Proposition~\ref{prop:ufd}, mutation over
$\Z$ gives the same normalised pattern as over $\Q$.

\begin{prop}[Finite calculation III]\label{prop:witness}
All $559$ positive components are realised over $\Q$. They give
$245$ distinct combinatorial types. The eight remaining seeds realise
the six types of Proposition~\ref{prop:weak}, all distinct from the
first $245$.
\end{prop}
\begin{proof}
\emph{Checking the initial seeds.}
The three exchange polynomials omit their own coordinates and have
minimum exponent zero in each variable. We check irreducibility by
Lemma~\ref{lem:line} using the accompanying triples $(p,a,b)$.
The primes $2$, $3$, $5$, $7$, and $11$ account for $726$, $530$,
$367$, $73$, and $5$ certificates, respectively.

\emph{Proving closure.}
For each initial seed $S$, Algorithm~\ref{alg:triangles} constructs
a candidate complex. An ordered triple $G$ of leading vectors records
the labelling of a triangle. Write $[G]$ for the underlying unordered
triple. We perform a mutation only when we discover a new triangle.
Lemma~\ref{lem:closure} will justify the remaining adjacencies.

\begin{algorithm}[H]
\caption{Constructing the triangles and a spanning tree}\label{alg:triangles}
\begin{pseudocode}
\State $G_0\gets$ the ordered standard basis of $\Z^3$
\State $T\gets\{[G_0]\}$ and start a queue with $(G_0,S)$
\While{the queue is nonempty}
  \State Remove the first pair $(G,U)$ from the queue
  \For{$i=1,2,3$}
    \State Form $H$ from $G$ by replacing the $i$th vector using \eqref{eq:leading} at $U$
    \CheckThat $H$ has three distinct entries
    \If{$[H]\notin T$}
      \CheckThat $|T|<90$
      \State Add $[H]$ to $T$ and mark the tree edge joining $[G]$ to $[H]$
      \State Append $(H,\mu_i U)$ to the queue
    \EndIf
    \State Record $[H]$ as the proposed neighbour of $[G]$ in direction $i$
  \EndFor
\EndWhile
\end{pseudocode}
\end{algorithm}

The queue empties for every seed. We check that each side belongs to
exactly two triangles, and that the proposed adjacencies agree in both
directions. The tree gives connectedness. Each vertex link is a single
cycle whose length agrees with Lemma~\ref{lem:cycles} at every incident
triangle. The complex is therefore a closed connected surface. Its
computed Euler characteristic is two, so it is a sphere. We complete
the marking procedure of Lemma~\ref{lem:closure} to prove closure.
Over the $567$ seeds we obtain $17\,198$
triangles and mark all $25\,797$ edges, of which $16\,631$ lie on the
trees and $9\,166$ are forced by the rank two periods.

\emph{Proving that the examples exhaust the components.}
Test the dependency graph at every triangle. Exactly $559$ examples
are all-strong. In each such example we take every ordering of each
triangle and follow its three rank two cycles. At each step we record
the Newton polygons and Laurent exponents of the actual seed. This
gives three words in the convention of Definition~\ref{def:word}.
Let $B_r$ be the set of distinct triples of words obtained from
example $r$.

By Lemma~\ref{lem:safe} and Proposition~\ref{prop:fibre}, each $B_r$
is the entire set of states of one positive component. The calculation
checks that the $559$ nonempty sets $B_r$ are pairwise disjoint.
Proposition~\ref{prop:upper} gives exactly $559$ positive components,
so every one occurs. This argument uses no agreement of state
numbers between the two calculations. As a further check, their
union has size $67\,708$, and the program matches every triple of
words and its multiplicity against the first calculation.

\emph{Counting the types.}
Comparing the incidence graphs gives $245$ different codes for the
all-strong examples. The table records how many components give each
code, grouped by multiplicity $r$.
\[
\begin{array}{c|rrrrrrrrrr}
r&1&2&3&4&5&6&7&8&9&12\\ \hline
\text{Number of codes}&118&47&38&16&10&6&6&1&1&2
\end{array}
\]
The counts sum to $245$, and weighting by $r$ gives $559$.
The other eight examples give six further codes. None occurs in
the first list.
\end{proof}

\begin{example}
Component $171$ gives $\mathrm{S244}$. Components $439$ and $545$
both give $\mathrm{S245}$, which has $20$ squares, two pentagons,
$10$ hexagons, and $15$ octagons. The seed of Example~\ref{ex:missing}
with $\lambda=0$ gives the same type as component $536$, although
its decorated states belong to component $552$.
\end{example}

%% file: sections/09-classification.tex
\section{The classification and a test for finite type}\label{sec:classification}

\begin{proof}[Proof of Theorem~\ref{thm:main}]
Proposition~\ref{prop:ufd} reduces the nonconstant case to fields.
For an all-strong finite pattern, Lemma~\ref{lem:safe} and
Propositions~\ref{prop:det} and~\ref{prop:fibre} place its labelled
clusters in a positive component. Proposition~\ref{prop:witness} gives
a rational example for every such component. By
Lemma~\ref{lem:development}, any finite pattern in the component
has the same cluster complex as that example. Thus the all-strong
case gives exactly $245$ types. Propositions~\ref{prop:weak}
and~\ref{prop:witness} give exactly six further types from patterns
containing a weak seed. All $251$ types occur over $\Q$.

For constant exchange polynomials, Proposition~\ref{prop:ufd} adds at most three
types. All three occur over $\Z$. They have four, six, and eight
vertices, respectively. The only nonconstant type with at most eight
vertices is the adjacent case with $f=5$ in Proposition~\ref{prop:weak}.
It has pentagonal facets and hence is not the cube. This proves (1)
and (2).

A pattern containing a weak seed or a constant exchange polynomial
has at most $16$ clusters by Propositions~\ref{prop:ufd}
and~\ref{prop:weak}. In the remaining case Proposition~\ref{prop:upper}
leaves only components $171$, $439$, and $545$ above $72$ clusters.
The first gives $86$ clusters. The last two give the same type with
$90$ clusters, by Proposition~\ref{prop:witness}. This proves (3).
\end{proof}

\begin{table}[htbp]
\centering
\begin{tabular}{rr@{\qquad\qquad}rr@{\qquad\qquad}rr}
\toprule
$N$ & Types &$N$ & Types &$N$ & Types\\
\midrule
8&1&30&16&52&6\\
10&4&32&14&54&6\\
12&5&34&7&56&2\\
14&8&36&15&60&3\\
16&9&38&8&62&2\\
18&12&40&9&64&2\\
20&13&42&11&68&3\\
22&12&44&8&70&2\\
24&19&46&7&72&4\\
26&16&48&7&86&1\\
28&12&50&6&90&1\\
\bottomrule
\end{tabular}
\caption{The $251$ types with nonconstant exchange polynomials, by
number $N$ of clusters. Allowing constant exchange polynomials adds one type
at each of $4$, $6$, and $8$ clusters.}\label{tab:distribution}
\end{table}

\begin{figure}[htbp]
\centering
\begin{minipage}{.485\linewidth}\centering
\input{figures/S244.tex}\\[.4em]
$\mathrm{S244}$, $86$ clusters
\end{minipage}\hfill
\begin{minipage}{.485\linewidth}\centering
\input{figures/S245.tex}\\[.4em]
$\mathrm{S245}$, $90$ clusters
\end{minipage}
\caption{Schlegel diagrams of the two largest exchange polytopes.
The outside face in each diagram is an octagon. The two pentagons
are shaded darkest.}\label{fig:largest}
\end{figure}

\clearpage
\begin{cor}\label{cor:decision}
For rank three seeds over the coefficient rings of
Theorem~\ref{thm:main}, finite type is decidable whenever mutation
and comparison up to coefficient units are effective.
\end{cor}
\begin{proof}
Write $[S]$ for the equivalence class of a seed $S$.
By Lemma~\ref{lem:rigid}, the number of such classes is the number
of clusters. Algorithm~\ref{alg:decision} applies the bound of
Theorem~\ref{thm:main} directly.

\begin{algorithm}[H]
\caption{Deciding finite type for a rank three seed $S$}\label{alg:decision}
\begin{pseudocode}
\State $\mathcal V\gets\{[S]\}$
\While{some class in $\mathcal V$ has not been examined}
  \State Choose a labelled representative $U$ of such a class and mark $[U]$ as examined
  \For{$i=1,2,3$}
    \State $\mathcal V\gets\mathcal V\cup\{[\mu_i U]\}$
    \If{$|\mathcal V|>90$}
      \State \Return infinite type
    \EndIf
  \EndFor
\EndWhile
\State \Return finite type
\end{pseudocode}
\end{algorithm}

Each class is examined at most once. If the list closes, connectedness
implies that we have found every class. Otherwise we reach a $91$st
class, which rules out finite type.
\end{proof}

This test does not bound the size of the expressions needed to compare
seed classes. Nor does the classification describe all coefficient
relations giving a fixed polytope. Even within one Newton polygon a
coefficient can change the degree of a common factor, as in
Example~\ref{ex:missing}.

%% file: figures/S244.tex
\begin{tikzpicture}[x=3.37cm,y=3.37cm,line join=round]
\coordinate (v0) at (0.119192,-0.613446);
\coordinate (v1) at (0.147098,-0.618365);
\coordinate (v2) at (0.117616,-0.584754);
\coordinate (v3) at (0.101376,-0.634632);
\coordinate (v4) at (0.174122,-0.584730);
\coordinate (v5) at (0.136611,-0.646772);
\coordinate (v6) at (0.055817,-0.563585);
\coordinate (v7) at (0.060322,-0.642057);
\coordinate (v8) at (0.255532,-0.549290);
\coordinate (v9) at (0.146462,-0.686046);
\coordinate (v10) at (-0.001732,-0.466854);
\coordinate (v11) at (0.026211,-0.615529);
\coordinate (v12) at (0.030672,-0.677551);
\coordinate (v13) at (0.294913,-0.466295);
\coordinate (v14) at (0.329490,-0.579905);
\coordinate (v15) at (0.076425,-0.716275);
\coordinate (v16) at (0.220181,-0.716926);
\coordinate (v17) at (-0.156913,-0.503003);
\coordinate (v18) at (0.121686,-0.327827);
\coordinate (v19) at (-0.032800,-0.645906);
\coordinate (v20) at (0.386311,-0.446569);
\coordinate (v21) at (0.269385,-0.380666);
\coordinate (v22) at (0.411077,-0.524395);
\coordinate (v23) at (0.335201,-0.657000);
\coordinate (v24) at (0.107426,-0.787448);
\coordinate (v25) at (-0.145423,-0.620490);
\coordinate (v26) at (-0.358626,-0.442825);
\coordinate (v27) at (0.114885,-0.084873);
\coordinate (v28) at (0.392477,-0.333862);
\coordinate (v29) at (0.486321,-0.592631);
\coordinate (v30) at (-0.013596,-0.893513);
\coordinate (v31) at (-0.317363,-0.646297);
\coordinate (v32) at (-0.477381,-0.185432);
\coordinate (v33) at (0.346245,-0.020774);
\coordinate (v34) at (-0.114885,0.084873);
\coordinate (v35) at (0.466549,-0.172725);
\coordinate (v36) at (0.699879,-0.536324);
\coordinate (v37) at (0.100534,-0.955461);
\coordinate (v38) at (-0.348189,-0.807747);
\coordinate (v39) at (-0.648584,0.036736);
\coordinate (v40) at (-0.346245,0.020774);
\coordinate (v41) at (0.477381,0.185432);
\coordinate (v42) at (-0.121686,0.327827);
\coordinate (v43) at (0.648584,-0.036736);
\coordinate (v44) at (0.705481,-0.662818);
\coordinate (v45) at (0.845647,-0.163462);
\coordinate (v46) at (-0.604524,-0.782253);
\coordinate (v47) at (-0.845647,0.163462);
\coordinate (v48) at (-0.466549,0.172725);
\coordinate (v49) at (0.358626,0.442825);
\coordinate (v50) at (-0.269385,0.380666);
\coordinate (v51) at (0.001732,0.466854);
\coordinate (v52) at (0.998553,0.053774);
\coordinate (v53) at (-0.998553,-0.053774);
\coordinate (v54) at (-0.699879,0.536324);
\coordinate (v55) at (-0.392477,0.333862);
\coordinate (v56) at (0.317363,0.646297);
\coordinate (v57) at (0.156913,0.503003);
\coordinate (v58) at (-0.294913,0.466295);
\coordinate (v59) at (-0.055817,0.563585);
\coordinate (v60) at (0.604524,0.782253);
\coordinate (v61) at (-0.705481,0.662818);
\coordinate (v62) at (-0.486321,0.592631);
\coordinate (v63) at (-0.386311,0.446569);
\coordinate (v64) at (0.348189,0.807747);
\coordinate (v65) at (0.145423,0.620490);
\coordinate (v66) at (-0.255532,0.549290);
\coordinate (v67) at (-0.026211,0.615529);
\coordinate (v68) at (-0.117616,0.584754);
\coordinate (v69) at (-0.100534,0.955461);
\coordinate (v70) at (-0.335201,0.657000);
\coordinate (v71) at (-0.411077,0.524395);
\coordinate (v72) at (0.013596,0.893513);
\coordinate (v73) at (0.032800,0.645906);
\coordinate (v74) at (-0.329490,0.579905);
\coordinate (v75) at (-0.174122,0.584730);
\coordinate (v76) at (-0.060322,0.642057);
\coordinate (v77) at (-0.119192,0.613446);
\coordinate (v78) at (-0.220181,0.716926);
\coordinate (v79) at (-0.107426,0.787448);
\coordinate (v80) at (-0.030672,0.677551);
\coordinate (v81) at (-0.147098,0.618365);
\coordinate (v82) at (-0.101376,0.634632);
\coordinate (v83) at (-0.146462,0.686046);
\coordinate (v84) at (-0.076425,0.716275);
\coordinate (v85) at (-0.136611,0.646772);
\fill[blue!23!black!23] (v1) -- (v4) -- (v8) -- (v14) -- (v23) -- (v16) -- (v9) -- (v5) -- cycle;
\fill[blue!23!black!23] (v2) -- (v4) -- (v8) -- (v13) -- (v21) -- (v18) -- (v10) -- (v6) -- cycle;
\fill[black!48] (v8) -- (v13) -- (v20) -- (v22) -- (v14) -- cycle;
\fill[white] (v0) -- (v1) -- (v4) -- (v2) -- cycle;
\fill[white] (v14) -- (v22) -- (v29) -- (v23) -- cycle;
\fill[white] (v0) -- (v1) -- (v5) -- (v3) -- cycle;
\fill[white] (v13) -- (v20) -- (v28) -- (v21) -- cycle;
\fill[blue!23!black!23] (v20) -- (v22) -- (v29) -- (v36) -- (v45) -- (v43) -- (v35) -- (v28) -- cycle;
\fill[black!14] (v0) -- (v2) -- (v6) -- (v11) -- (v7) -- (v3) -- cycle;
\fill[white] (v9) -- (v15) -- (v24) -- (v16) -- cycle;
\fill[blue!23!black!23] (v10) -- (v17) -- (v26) -- (v32) -- (v40) -- (v34) -- (v27) -- (v18) -- cycle;
\fill[blue!23!black!23] (v12) -- (v15) -- (v24) -- (v30) -- (v38) -- (v31) -- (v25) -- (v19) -- cycle;
\fill[blue!23!black!23] (v16) -- (v23) -- (v29) -- (v36) -- (v44) -- (v37) -- (v30) -- (v24) -- cycle;
\fill[black!14] (v3) -- (v5) -- (v9) -- (v15) -- (v12) -- (v7) -- cycle;
\fill[black!14] (v18) -- (v21) -- (v28) -- (v35) -- (v33) -- (v27) -- cycle;
\fill[blue!23!black!23] (v27) -- (v33) -- (v41) -- (v49) -- (v57) -- (v51) -- (v42) -- (v34) -- cycle;
\fill[black!14] (v6) -- (v10) -- (v17) -- (v25) -- (v19) -- (v11) -- cycle;
\fill[white] (v7) -- (v11) -- (v19) -- (v12) -- cycle;
\fill[white] (v33) -- (v35) -- (v43) -- (v41) -- cycle;
\fill[white] (v17) -- (v25) -- (v31) -- (v26) -- cycle;
\fill[white] (v36) -- (v44) -- (v52) -- (v45) -- cycle;
\fill[blue!23!black!23] (v39) -- (v47) -- (v54) -- (v62) -- (v71) -- (v63) -- (v55) -- (v48) -- cycle;
\fill[white] (v30) -- (v37) -- (v46) -- (v38) -- cycle;
\fill[blue!23!black!23] (v56) -- (v64) -- (v72) -- (v79) -- (v84) -- (v80) -- (v73) -- (v65) -- cycle;
\fill[white] (v32) -- (v39) -- (v48) -- (v40) -- cycle;
\fill[blue!23!black!23] (v41) -- (v43) -- (v45) -- (v52) -- (v60) -- (v64) -- (v56) -- (v49) -- cycle;
\fill[blue!23!black!23] (v26) -- (v31) -- (v38) -- (v46) -- (v53) -- (v47) -- (v39) -- (v32) -- cycle;
\fill[blue!23!black!23] (v42) -- (v50) -- (v58) -- (v66) -- (v75) -- (v68) -- (v59) -- (v51) -- cycle;
\fill[white] (v47) -- (v53) -- (v61) -- (v54) -- cycle;
\fill[white] (v49) -- (v56) -- (v65) -- (v57) -- cycle;
\fill[white] (v60) -- (v64) -- (v72) -- (v69) -- cycle;
\fill[black!14] (v34) -- (v40) -- (v48) -- (v55) -- (v50) -- (v42) -- cycle;
\fill[blue!23!black!23] (v66) -- (v74) -- (v70) -- (v78) -- (v83) -- (v85) -- (v81) -- (v75) -- cycle;
\fill[white] (v50) -- (v55) -- (v63) -- (v58) -- cycle;
\fill[black!14] (v59) -- (v67) -- (v76) -- (v82) -- (v77) -- (v68) -- cycle;
\fill[blue!23!black!23] (v54) -- (v61) -- (v69) -- (v72) -- (v79) -- (v78) -- (v70) -- (v62) -- cycle;
\fill[white] (v62) -- (v70) -- (v74) -- (v71) -- cycle;
\fill[black!14] (v51) -- (v57) -- (v65) -- (v73) -- (v67) -- (v59) -- cycle;
\fill[white] (v78) -- (v79) -- (v84) -- (v83) -- cycle;
\fill[white] (v67) -- (v73) -- (v80) -- (v76) -- cycle;
\fill[black!48] (v58) -- (v63) -- (v71) -- (v74) -- (v66) -- cycle;
\fill[white] (v77) -- (v81) -- (v85) -- (v82) -- cycle;
\fill[black!14] (v76) -- (v80) -- (v84) -- (v83) -- (v85) -- (v82) -- cycle;
\fill[white] (v68) -- (v75) -- (v81) -- (v77) -- cycle;
\draw[line width=.4pt] (v0) -- (v1);
\draw[line width=.4pt] (v0) -- (v2);
\draw[line width=.4pt] (v0) -- (v3);
\draw[line width=.4pt] (v1) -- (v4);
\draw[line width=.4pt] (v1) -- (v5);
\draw[line width=.4pt] (v2) -- (v4);
\draw[line width=.4pt] (v2) -- (v6);
\draw[line width=.4pt] (v3) -- (v5);
\draw[line width=.4pt] (v3) -- (v7);
\draw[line width=.4pt] (v4) -- (v8);
\draw[line width=.4pt] (v5) -- (v9);
\draw[line width=.4pt] (v6) -- (v10);
\draw[line width=.4pt] (v6) -- (v11);
\draw[line width=.4pt] (v7) -- (v11);
\draw[line width=.4pt] (v7) -- (v12);
\draw[line width=.4pt] (v8) -- (v13);
\draw[line width=.4pt] (v8) -- (v14);
\draw[line width=.4pt] (v9) -- (v15);
\draw[line width=.4pt] (v9) -- (v16);
\draw[line width=.4pt] (v10) -- (v17);
\draw[line width=.4pt] (v10) -- (v18);
\draw[line width=.4pt] (v11) -- (v19);
\draw[line width=.4pt] (v12) -- (v15);
\draw[line width=.4pt] (v12) -- (v19);
\draw[line width=.4pt] (v13) -- (v20);
\draw[line width=.4pt] (v13) -- (v21);
\draw[line width=.4pt] (v14) -- (v22);
\draw[line width=.4pt] (v14) -- (v23);
\draw[line width=.4pt] (v15) -- (v24);
\draw[line width=.4pt] (v16) -- (v23);
\draw[line width=.4pt] (v16) -- (v24);
\draw[line width=.4pt] (v17) -- (v25);
\draw[line width=.4pt] (v17) -- (v26);
\draw[line width=.4pt] (v18) -- (v21);
\draw[line width=.4pt] (v18) -- (v27);
\draw[line width=.4pt] (v19) -- (v25);
\draw[line width=.4pt] (v20) -- (v22);
\draw[line width=.4pt] (v20) -- (v28);
\draw[line width=.4pt] (v21) -- (v28);
\draw[line width=.4pt] (v22) -- (v29);
\draw[line width=.4pt] (v23) -- (v29);
\draw[line width=.4pt] (v24) -- (v30);
\draw[line width=.4pt] (v25) -- (v31);
\draw[line width=.4pt] (v26) -- (v31);
\draw[line width=.4pt] (v26) -- (v32);
\draw[line width=.4pt] (v27) -- (v33);
\draw[line width=.4pt] (v27) -- (v34);
\draw[line width=.4pt] (v28) -- (v35);
\draw[line width=.4pt] (v29) -- (v36);
\draw[line width=.4pt] (v30) -- (v37);
\draw[line width=.4pt] (v30) -- (v38);
\draw[line width=.4pt] (v31) -- (v38);
\draw[line width=.4pt] (v32) -- (v39);
\draw[line width=.4pt] (v32) -- (v40);
\draw[line width=.4pt] (v33) -- (v35);
\draw[line width=.4pt] (v33) -- (v41);
\draw[line width=.4pt] (v34) -- (v40);
\draw[line width=.4pt] (v34) -- (v42);
\draw[line width=.4pt] (v35) -- (v43);
\draw[line width=.4pt] (v36) -- (v44);
\draw[line width=.4pt] (v36) -- (v45);
\draw[line width=.4pt] (v37) -- (v44);
\draw[line width=.4pt] (v37) -- (v46);
\draw[line width=.4pt] (v38) -- (v46);
\draw[line width=.4pt] (v39) -- (v47);
\draw[line width=.4pt] (v39) -- (v48);
\draw[line width=.4pt] (v40) -- (v48);
\draw[line width=.4pt] (v41) -- (v43);
\draw[line width=.4pt] (v41) -- (v49);
\draw[line width=.4pt] (v42) -- (v50);
\draw[line width=.4pt] (v42) -- (v51);
\draw[line width=.4pt] (v43) -- (v45);
\draw[line width=.4pt] (v44) -- (v52);
\draw[line width=.4pt] (v45) -- (v52);
\draw[line width=.4pt] (v46) -- (v53);
\draw[line width=.4pt] (v47) -- (v53);
\draw[line width=.4pt] (v47) -- (v54);
\draw[line width=.4pt] (v48) -- (v55);
\draw[line width=.4pt] (v49) -- (v56);
\draw[line width=.4pt] (v49) -- (v57);
\draw[line width=.4pt] (v50) -- (v55);
\draw[line width=.4pt] (v50) -- (v58);
\draw[line width=.4pt] (v51) -- (v57);
\draw[line width=.4pt] (v51) -- (v59);
\draw[line width=.4pt] (v52) -- (v60);
\draw[line width=.4pt] (v53) -- (v61);
\draw[line width=.4pt] (v54) -- (v61);
\draw[line width=.4pt] (v54) -- (v62);
\draw[line width=.4pt] (v55) -- (v63);
\draw[line width=.4pt] (v56) -- (v64);
\draw[line width=.4pt] (v56) -- (v65);
\draw[line width=.4pt] (v57) -- (v65);
\draw[line width=.4pt] (v58) -- (v63);
\draw[line width=.4pt] (v58) -- (v66);
\draw[line width=.4pt] (v59) -- (v67);
\draw[line width=.4pt] (v59) -- (v68);
\draw[line width=.4pt] (v60) -- (v64);
\draw[line width=.4pt] (v60) -- (v69);
\draw[line width=.4pt] (v61) -- (v69);
\draw[line width=.4pt] (v62) -- (v70);
\draw[line width=.4pt] (v62) -- (v71);
\draw[line width=.4pt] (v63) -- (v71);
\draw[line width=.4pt] (v64) -- (v72);
\draw[line width=.4pt] (v65) -- (v73);
\draw[line width=.4pt] (v66) -- (v74);
\draw[line width=.4pt] (v66) -- (v75);
\draw[line width=.4pt] (v67) -- (v73);
\draw[line width=.4pt] (v67) -- (v76);
\draw[line width=.4pt] (v68) -- (v75);
\draw[line width=.4pt] (v68) -- (v77);
\draw[line width=.4pt] (v69) -- (v72);
\draw[line width=.4pt] (v70) -- (v74);
\draw[line width=.4pt] (v70) -- (v78);
\draw[line width=.4pt] (v71) -- (v74);
\draw[line width=.4pt] (v72) -- (v79);
\draw[line width=.4pt] (v73) -- (v80);
\draw[line width=.4pt] (v75) -- (v81);
\draw[line width=.4pt] (v76) -- (v80);
\draw[line width=.4pt] (v76) -- (v82);
\draw[line width=.4pt] (v77) -- (v81);
\draw[line width=.4pt] (v77) -- (v82);
\draw[line width=.4pt] (v78) -- (v79);
\draw[line width=.4pt] (v78) -- (v83);
\draw[line width=.4pt] (v79) -- (v84);
\draw[line width=.4pt] (v80) -- (v84);
\draw[line width=.4pt] (v81) -- (v85);
\draw[line width=.4pt] (v82) -- (v85);
\draw[line width=.4pt] (v83) -- (v84);
\draw[line width=.4pt] (v83) -- (v85);
\fill (v0) circle[radius=.77pt];
\fill (v1) circle[radius=.77pt];
\fill (v2) circle[radius=.77pt];
\fill (v3) circle[radius=.77pt];
\fill (v4) circle[radius=.77pt];
\fill (v5) circle[radius=.77pt];
\fill (v6) circle[radius=.77pt];
\fill (v7) circle[radius=.77pt];
\fill (v8) circle[radius=.77pt];
\fill (v9) circle[radius=.77pt];
\fill (v10) circle[radius=.77pt];
\fill (v11) circle[radius=.77pt];
\fill (v12) circle[radius=.77pt];
\fill (v13) circle[radius=.77pt];
\fill (v14) circle[radius=.77pt];
\fill (v15) circle[radius=.77pt];
\fill (v16) circle[radius=.77pt];
\fill (v17) circle[radius=.77pt];
\fill (v18) circle[radius=.77pt];
\fill (v19) circle[radius=.77pt];
\fill (v20) circle[radius=.77pt];
\fill (v21) circle[radius=.77pt];
\fill (v22) circle[radius=.77pt];
\fill (v23) circle[radius=.77pt];
\fill (v24) circle[radius=.77pt];
\fill (v25) circle[radius=.77pt];
\fill (v26) circle[radius=.77pt];
\fill (v27) circle[radius=.77pt];
\fill (v28) circle[radius=.77pt];
\fill (v29) circle[radius=.77pt];
\fill (v30) circle[radius=.77pt];
\fill (v31) circle[radius=.77pt];
\fill (v32) circle[radius=.77pt];
\fill (v33) circle[radius=.77pt];
\fill (v34) circle[radius=.77pt];
\fill (v35) circle[radius=.77pt];
\fill (v36) circle[radius=.77pt];
\fill (v37) circle[radius=.77pt];
\fill (v38) circle[radius=.77pt];
\fill (v39) circle[radius=.77pt];
\fill (v40) circle[radius=.77pt];
\fill (v41) circle[radius=.77pt];
\fill (v42) circle[radius=.77pt];
\fill (v43) circle[radius=.77pt];
\fill (v44) circle[radius=.77pt];
\fill (v45) circle[radius=.77pt];
\fill (v46) circle[radius=.77pt];
\fill (v47) circle[radius=.77pt];
\fill (v48) circle[radius=.77pt];
\fill (v49) circle[radius=.77pt];
\fill (v50) circle[radius=.77pt];
\fill (v51) circle[radius=.77pt];
\fill (v52) circle[radius=.77pt];
\fill (v53) circle[radius=.77pt];
\fill (v54) circle[radius=.77pt];
\fill (v55) circle[radius=.77pt];
\fill (v56) circle[radius=.77pt];
\fill (v57) circle[radius=.77pt];
\fill (v58) circle[radius=.77pt];
\fill (v59) circle[radius=.77pt];
\fill (v60) circle[radius=.77pt];
\fill (v61) circle[radius=.77pt];
\fill (v62) circle[radius=.77pt];
\fill (v63) circle[radius=.77pt];
\fill (v64) circle[radius=.77pt];
\fill (v65) circle[radius=.77pt];
\fill (v66) circle[radius=.77pt];
\fill (v67) circle[radius=.77pt];
\fill (v68) circle[radius=.77pt];
\fill (v69) circle[radius=.77pt];
\fill (v70) circle[radius=.77pt];
\fill (v71) circle[radius=.77pt];
\fill (v72) circle[radius=.77pt];
\fill (v73) circle[radius=.77pt];
\fill (v74) circle[radius=.77pt];
\fill (v75) circle[radius=.77pt];
\fill (v76) circle[radius=.77pt];
\fill (v77) circle[radius=.77pt];
\fill (v78) circle[radius=.77pt];
\fill (v79) circle[radius=.77pt];
\fill (v80) circle[radius=.77pt];
\fill (v81) circle[radius=.77pt];
\fill (v82) circle[radius=.77pt];
\fill (v83) circle[radius=.77pt];
\fill (v84) circle[radius=.77pt];
\fill (v85) circle[radius=.77pt];
\end{tikzpicture}

%% file: figures/S245.tex
\begin{tikzpicture}[x=3.37cm,y=3.37cm,line join=round]
\coordinate (v0) at (-0.135649,-0.607899);
\coordinate (v1) at (-0.112725,-0.632644);
\coordinate (v2) at (-0.132545,-0.571598);
\coordinate (v3) at (-0.168760,-0.617439);
\coordinate (v4) at (-0.067392,-0.639386);
\coordinate (v5) at (-0.148503,-0.648508);
\coordinate (v6) at (-0.060156,-0.554611);
\coordinate (v7) at (-0.186596,-0.561098);
\coordinate (v8) at (-0.202539,-0.593271);
\coordinate (v9) at (-0.031235,-0.610525);
\coordinate (v10) at (-0.034537,-0.676517);
\coordinate (v11) at (-0.151381,-0.689199);
\coordinate (v12) at (0.003098,-0.459471);
\coordinate (v13) at (-0.237372,-0.532011);
\coordinate (v14) at (-0.254881,-0.578437);
\coordinate (v15) at (0.030607,-0.642904);
\coordinate (v16) at (-0.079673,-0.716968);
\coordinate (v17) at (-0.218116,-0.721161);
\coordinate (v18) at (-0.116404,-0.323443);
\coordinate (v19) at (0.156865,-0.496969);
\coordinate (v20) at (-0.277612,-0.468237);
\coordinate (v21) at (-0.316659,-0.593701);
\coordinate (v22) at (0.145442,-0.616327);
\coordinate (v23) at (-0.107029,-0.788402);
\coordinate (v24) at (-0.327439,-0.665472);
\coordinate (v25) at (-0.112506,-0.085304);
\coordinate (v26) at (-0.258368,-0.379746);
\coordinate (v27) at (0.359248,-0.436580);
\coordinate (v28) at (-0.373353,-0.453393);
\coordinate (v29) at (-0.398745,-0.534994);
\coordinate (v30) at (0.319483,-0.641877);
\coordinate (v31) at (0.017415,-0.893057);
\coordinate (v32) at (-0.476217,-0.602896);
\coordinate (v33) at (0.112506,0.085304);
\coordinate (v34) at (-0.342486,-0.024875);
\coordinate (v35) at (-0.382352,-0.337629);
\coordinate (v36) at (0.475577,-0.178592);
\coordinate (v37) at (0.352294,-0.804798);
\coordinate (v38) at (-0.093037,-0.955011);
\coordinate (v39) at (-0.691843,-0.546288);
\coordinate (v40) at (0.342486,0.024875);
\coordinate (v41) at (0.116404,0.323443);
\coordinate (v42) at (-0.475577,0.178592);
\coordinate (v43) at (-0.459998,-0.178005);
\coordinate (v44) at (0.644769,0.045103);
\coordinate (v45) at (0.610561,-0.777477);
\coordinate (v46) at (-0.697354,-0.669483);
\coordinate (v47) at (-0.842248,-0.174398);
\coordinate (v48) at (0.459998,0.178005);
\coordinate (v49) at (-0.003098,0.459471);
\coordinate (v50) at (0.258368,0.379746);
\coordinate (v51) at (-0.644769,-0.045103);
\coordinate (v52) at (-0.359248,0.436580);
\coordinate (v53) at (0.842248,0.174398);
\coordinate (v54) at (0.999078,-0.042940);
\coordinate (v55) at (-0.999078,0.042940);
\coordinate (v56) at (0.382352,0.337629);
\coordinate (v57) at (0.060156,0.554611);
\coordinate (v58) at (-0.156865,0.496969);
\coordinate (v59) at (0.277612,0.468237);
\coordinate (v60) at (-0.319483,0.641877);
\coordinate (v61) at (0.691843,0.546288);
\coordinate (v62) at (0.697354,0.669483);
\coordinate (v63) at (-0.610561,0.777477);
\coordinate (v64) at (0.373353,0.453393);
\coordinate (v65) at (0.132545,0.571598);
\coordinate (v66) at (0.031235,0.610525);
\coordinate (v67) at (-0.145442,0.616327);
\coordinate (v68) at (0.237372,0.532011);
\coordinate (v69) at (-0.352294,0.804798);
\coordinate (v70) at (0.476217,0.602896);
\coordinate (v71) at (0.093037,0.955011);
\coordinate (v72) at (0.398745,0.534994);
\coordinate (v73) at (0.186596,0.561098);
\coordinate (v74) at (0.135649,0.607899);
\coordinate (v75) at (0.067392,0.639386);
\coordinate (v76) at (-0.030607,0.642904);
\coordinate (v77) at (0.254881,0.578437);
\coordinate (v78) at (-0.017415,0.893057);
\coordinate (v79) at (0.327439,0.665472);
\coordinate (v80) at (0.316659,0.593701);
\coordinate (v81) at (0.202539,0.593271);
\coordinate (v82) at (0.112725,0.632644);
\coordinate (v83) at (0.168760,0.617439);
\coordinate (v84) at (0.034537,0.676517);
\coordinate (v85) at (0.107029,0.788402);
\coordinate (v86) at (0.218116,0.721161);
\coordinate (v87) at (0.148503,0.648508);
\coordinate (v88) at (0.079673,0.716968);
\coordinate (v89) at (0.151381,0.689199);
\fill[black!14] (v1) -- (v4) -- (v10) -- (v16) -- (v11) -- (v5) -- cycle;
\fill[white] (v4) -- (v9) -- (v15) -- (v10) -- cycle;
\fill[black!14] (v0) -- (v1) -- (v4) -- (v9) -- (v6) -- (v2) -- cycle;
\fill[white] (v0) -- (v1) -- (v5) -- (v3) -- cycle;
\fill[black!14] (v6) -- (v9) -- (v15) -- (v22) -- (v19) -- (v12) -- cycle;
\fill[white] (v11) -- (v16) -- (v23) -- (v17) -- cycle;
\fill[black!48] (v0) -- (v2) -- (v7) -- (v8) -- (v3) -- cycle;
\fill[blue!23!black!23] (v10) -- (v15) -- (v22) -- (v30) -- (v37) -- (v31) -- (v23) -- (v16) -- cycle;
\fill[blue!23!black!23] (v17) -- (v23) -- (v31) -- (v38) -- (v46) -- (v39) -- (v32) -- (v24) -- cycle;
\fill[blue!23!black!23] (v2) -- (v6) -- (v12) -- (v18) -- (v26) -- (v20) -- (v13) -- (v7) -- cycle;
\fill[blue!23!black!23] (v3) -- (v5) -- (v11) -- (v17) -- (v24) -- (v21) -- (v14) -- (v8) -- cycle;
\fill[blue!23!black!23] (v27) -- (v30) -- (v37) -- (v45) -- (v54) -- (v53) -- (v44) -- (v36) -- cycle;
\fill[black!14] (v13) -- (v14) -- (v21) -- (v29) -- (v28) -- (v20) -- cycle;
\fill[white] (v19) -- (v22) -- (v30) -- (v27) -- cycle;
\fill[black!14] (v18) -- (v25) -- (v34) -- (v43) -- (v35) -- (v26) -- cycle;
\fill[white] (v7) -- (v8) -- (v14) -- (v13) -- cycle;
\fill[white] (v31) -- (v37) -- (v45) -- (v38) -- cycle;
\fill[blue!23!black!23] (v12) -- (v18) -- (v25) -- (v33) -- (v40) -- (v36) -- (v27) -- (v19) -- cycle;
\fill[white] (v21) -- (v24) -- (v32) -- (v29) -- cycle;
\fill[blue!23!black!23] (v42) -- (v51) -- (v47) -- (v55) -- (v63) -- (v69) -- (v60) -- (v52) -- cycle;
\fill[black!14] (v33) -- (v40) -- (v48) -- (v56) -- (v50) -- (v41) -- cycle;
\fill[white] (v20) -- (v26) -- (v35) -- (v28) -- cycle;
\fill[white] (v39) -- (v46) -- (v55) -- (v47) -- cycle;
\fill[blue!23!black!23] (v61) -- (v62) -- (v71) -- (v78) -- (v85) -- (v86) -- (v79) -- (v70) -- cycle;
\fill[blue!23!black!23] (v28) -- (v29) -- (v32) -- (v39) -- (v47) -- (v51) -- (v43) -- (v35) -- cycle;
\fill[white] (v36) -- (v40) -- (v48) -- (v44) -- cycle;
\fill[white] (v34) -- (v42) -- (v51) -- (v43) -- cycle;
\fill[blue!23!black!23] (v25) -- (v33) -- (v41) -- (v49) -- (v58) -- (v52) -- (v42) -- (v34) -- cycle;
\fill[white] (v53) -- (v54) -- (v62) -- (v61) -- cycle;
\fill[black!14] (v49) -- (v57) -- (v66) -- (v76) -- (v67) -- (v58) -- cycle;
\fill[white] (v63) -- (v69) -- (v78) -- (v71) -- cycle;
\fill[black!14] (v59) -- (v64) -- (v72) -- (v80) -- (v77) -- (v68) -- cycle;
\fill[blue!23!black!23] (v44) -- (v48) -- (v56) -- (v64) -- (v72) -- (v70) -- (v61) -- (v53) -- cycle;
\fill[white] (v52) -- (v58) -- (v67) -- (v60) -- cycle;
\fill[blue!23!black!23] (v41) -- (v49) -- (v57) -- (v65) -- (v73) -- (v68) -- (v59) -- (v50) -- cycle;
\fill[black!14] (v75) -- (v82) -- (v87) -- (v89) -- (v88) -- (v84) -- cycle;
\fill[white] (v50) -- (v56) -- (v64) -- (v59) -- cycle;
\fill[white] (v70) -- (v72) -- (v80) -- (v79) -- cycle;
\fill[blue!23!black!23] (v60) -- (v67) -- (v76) -- (v84) -- (v88) -- (v85) -- (v78) -- (v69) -- cycle;
\fill[black!48] (v65) -- (v73) -- (v81) -- (v83) -- (v74) -- cycle;
\fill[white] (v85) -- (v86) -- (v89) -- (v88) -- cycle;
\fill[white] (v66) -- (v75) -- (v84) -- (v76) -- cycle;
\fill[blue!23!black!23] (v77) -- (v80) -- (v79) -- (v86) -- (v89) -- (v87) -- (v83) -- (v81) -- cycle;
\fill[black!14] (v57) -- (v65) -- (v74) -- (v82) -- (v75) -- (v66) -- cycle;
\fill[white] (v68) -- (v73) -- (v81) -- (v77) -- cycle;
\fill[white] (v74) -- (v82) -- (v87) -- (v83) -- cycle;
\draw[line width=.4pt] (v0) -- (v1);
\draw[line width=.4pt] (v0) -- (v2);
\draw[line width=.4pt] (v0) -- (v3);
\draw[line width=.4pt] (v1) -- (v4);
\draw[line width=.4pt] (v1) -- (v5);
\draw[line width=.4pt] (v2) -- (v6);
\draw[line width=.4pt] (v2) -- (v7);
\draw[line width=.4pt] (v3) -- (v5);
\draw[line width=.4pt] (v3) -- (v8);
\draw[line width=.4pt] (v4) -- (v9);
\draw[line width=.4pt] (v4) -- (v10);
\draw[line width=.4pt] (v5) -- (v11);
\draw[line width=.4pt] (v6) -- (v9);
\draw[line width=.4pt] (v6) -- (v12);
\draw[line width=.4pt] (v7) -- (v8);
\draw[line width=.4pt] (v7) -- (v13);
\draw[line width=.4pt] (v8) -- (v14);
\draw[line width=.4pt] (v9) -- (v15);
\draw[line width=.4pt] (v10) -- (v15);
\draw[line width=.4pt] (v10) -- (v16);
\draw[line width=.4pt] (v11) -- (v16);
\draw[line width=.4pt] (v11) -- (v17);
\draw[line width=.4pt] (v12) -- (v18);
\draw[line width=.4pt] (v12) -- (v19);
\draw[line width=.4pt] (v13) -- (v14);
\draw[line width=.4pt] (v13) -- (v20);
\draw[line width=.4pt] (v14) -- (v21);
\draw[line width=.4pt] (v15) -- (v22);
\draw[line width=.4pt] (v16) -- (v23);
\draw[line width=.4pt] (v17) -- (v23);
\draw[line width=.4pt] (v17) -- (v24);
\draw[line width=.4pt] (v18) -- (v25);
\draw[line width=.4pt] (v18) -- (v26);
\draw[line width=.4pt] (v19) -- (v22);
\draw[line width=.4pt] (v19) -- (v27);
\draw[line width=.4pt] (v20) -- (v26);
\draw[line width=.4pt] (v20) -- (v28);
\draw[line width=.4pt] (v21) -- (v24);
\draw[line width=.4pt] (v21) -- (v29);
\draw[line width=.4pt] (v22) -- (v30);
\draw[line width=.4pt] (v23) -- (v31);
\draw[line width=.4pt] (v24) -- (v32);
\draw[line width=.4pt] (v25) -- (v33);
\draw[line width=.4pt] (v25) -- (v34);
\draw[line width=.4pt] (v26) -- (v35);
\draw[line width=.4pt] (v27) -- (v30);
\draw[line width=.4pt] (v27) -- (v36);
\draw[line width=.4pt] (v28) -- (v29);
\draw[line width=.4pt] (v28) -- (v35);
\draw[line width=.4pt] (v29) -- (v32);
\draw[line width=.4pt] (v30) -- (v37);
\draw[line width=.4pt] (v31) -- (v37);
\draw[line width=.4pt] (v31) -- (v38);
\draw[line width=.4pt] (v32) -- (v39);
\draw[line width=.4pt] (v33) -- (v40);
\draw[line width=.4pt] (v33) -- (v41);
\draw[line width=.4pt] (v34) -- (v42);
\draw[line width=.4pt] (v34) -- (v43);
\draw[line width=.4pt] (v35) -- (v43);
\draw[line width=.4pt] (v36) -- (v40);
\draw[line width=.4pt] (v36) -- (v44);
\draw[line width=.4pt] (v37) -- (v45);
\draw[line width=.4pt] (v38) -- (v45);
\draw[line width=.4pt] (v38) -- (v46);
\draw[line width=.4pt] (v39) -- (v46);
\draw[line width=.4pt] (v39) -- (v47);
\draw[line width=.4pt] (v40) -- (v48);
\draw[line width=.4pt] (v41) -- (v49);
\draw[line width=.4pt] (v41) -- (v50);
\draw[line width=.4pt] (v42) -- (v51);
\draw[line width=.4pt] (v42) -- (v52);
\draw[line width=.4pt] (v43) -- (v51);
\draw[line width=.4pt] (v44) -- (v48);
\draw[line width=.4pt] (v44) -- (v53);
\draw[line width=.4pt] (v45) -- (v54);
\draw[line width=.4pt] (v46) -- (v55);
\draw[line width=.4pt] (v47) -- (v51);
\draw[line width=.4pt] (v47) -- (v55);
\draw[line width=.4pt] (v48) -- (v56);
\draw[line width=.4pt] (v49) -- (v57);
\draw[line width=.4pt] (v49) -- (v58);
\draw[line width=.4pt] (v50) -- (v56);
\draw[line width=.4pt] (v50) -- (v59);
\draw[line width=.4pt] (v52) -- (v58);
\draw[line width=.4pt] (v52) -- (v60);
\draw[line width=.4pt] (v53) -- (v54);
\draw[line width=.4pt] (v53) -- (v61);
\draw[line width=.4pt] (v54) -- (v62);
\draw[line width=.4pt] (v55) -- (v63);
\draw[line width=.4pt] (v56) -- (v64);
\draw[line width=.4pt] (v57) -- (v65);
\draw[line width=.4pt] (v57) -- (v66);
\draw[line width=.4pt] (v58) -- (v67);
\draw[line width=.4pt] (v59) -- (v64);
\draw[line width=.4pt] (v59) -- (v68);
\draw[line width=.4pt] (v60) -- (v67);
\draw[line width=.4pt] (v60) -- (v69);
\draw[line width=.4pt] (v61) -- (v62);
\draw[line width=.4pt] (v61) -- (v70);
\draw[line width=.4pt] (v62) -- (v71);
\draw[line width=.4pt] (v63) -- (v69);
\draw[line width=.4pt] (v63) -- (v71);
\draw[line width=.4pt] (v64) -- (v72);
\draw[line width=.4pt] (v65) -- (v73);
\draw[line width=.4pt] (v65) -- (v74);
\draw[line width=.4pt] (v66) -- (v75);
\draw[line width=.4pt] (v66) -- (v76);
\draw[line width=.4pt] (v67) -- (v76);
\draw[line width=.4pt] (v68) -- (v73);
\draw[line width=.4pt] (v68) -- (v77);
\draw[line width=.4pt] (v69) -- (v78);
\draw[line width=.4pt] (v70) -- (v72);
\draw[line width=.4pt] (v70) -- (v79);
\draw[line width=.4pt] (v71) -- (v78);
\draw[line width=.4pt] (v72) -- (v80);
\draw[line width=.4pt] (v73) -- (v81);
\draw[line width=.4pt] (v74) -- (v82);
\draw[line width=.4pt] (v74) -- (v83);
\draw[line width=.4pt] (v75) -- (v82);
\draw[line width=.4pt] (v75) -- (v84);
\draw[line width=.4pt] (v76) -- (v84);
\draw[line width=.4pt] (v77) -- (v80);
\draw[line width=.4pt] (v77) -- (v81);
\draw[line width=.4pt] (v78) -- (v85);
\draw[line width=.4pt] (v79) -- (v80);
\draw[line width=.4pt] (v79) -- (v86);
\draw[line width=.4pt] (v81) -- (v83);
\draw[line width=.4pt] (v82) -- (v87);
\draw[line width=.4pt] (v83) -- (v87);
\draw[line width=.4pt] (v84) -- (v88);
\draw[line width=.4pt] (v85) -- (v86);
\draw[line width=.4pt] (v85) -- (v88);
\draw[line width=.4pt] (v86) -- (v89);
\draw[line width=.4pt] (v87) -- (v89);
\draw[line width=.4pt] (v88) -- (v89);
\fill (v0) circle[radius=.77pt];
\fill (v1) circle[radius=.77pt];
\fill (v2) circle[radius=.77pt];
\fill (v3) circle[radius=.77pt];
\fill (v4) circle[radius=.77pt];
\fill (v5) circle[radius=.77pt];
\fill (v6) circle[radius=.77pt];
\fill (v7) circle[radius=.77pt];
\fill (v8) circle[radius=.77pt];
\fill (v9) circle[radius=.77pt];
\fill (v10) circle[radius=.77pt];
\fill (v11) circle[radius=.77pt];
\fill (v12) circle[radius=.77pt];
\fill (v13) circle[radius=.77pt];
\fill (v14) circle[radius=.77pt];
\fill (v15) circle[radius=.77pt];
\fill (v16) circle[radius=.77pt];
\fill (v17) circle[radius=.77pt];
\fill (v18) circle[radius=.77pt];
\fill (v19) circle[radius=.77pt];
\fill (v20) circle[radius=.77pt];
\fill (v21) circle[radius=.77pt];
\fill (v22) circle[radius=.77pt];
\fill (v23) circle[radius=.77pt];
\fill (v24) circle[radius=.77pt];
\fill (v25) circle[radius=.77pt];
\fill (v26) circle[radius=.77pt];
\fill (v27) circle[radius=.77pt];
\fill (v28) circle[radius=.77pt];
\fill (v29) circle[radius=.77pt];
\fill (v30) circle[radius=.77pt];
\fill (v31) circle[radius=.77pt];
\fill (v32) circle[radius=.77pt];
\fill (v33) circle[radius=.77pt];
\fill (v34) circle[radius=.77pt];
\fill (v35) circle[radius=.77pt];
\fill (v36) circle[radius=.77pt];
\fill (v37) circle[radius=.77pt];
\fill (v38) circle[radius=.77pt];
\fill (v39) circle[radius=.77pt];
\fill (v40) circle[radius=.77pt];
\fill (v41) circle[radius=.77pt];
\fill (v42) circle[radius=.77pt];
\fill (v43) circle[radius=.77pt];
\fill (v44) circle[radius=.77pt];
\fill (v45) circle[radius=.77pt];
\fill (v46) circle[radius=.77pt];
\fill (v47) circle[radius=.77pt];
\fill (v48) circle[radius=.77pt];
\fill (v49) circle[radius=.77pt];
\fill (v50) circle[radius=.77pt];
\fill (v51) circle[radius=.77pt];
\fill (v52) circle[radius=.77pt];
\fill (v53) circle[radius=.77pt];
\fill (v54) circle[radius=.77pt];
\fill (v55) circle[radius=.77pt];
\fill (v56) circle[radius=.77pt];
\fill (v57) circle[radius=.77pt];
\fill (v58) circle[radius=.77pt];
\fill (v59) circle[radius=.77pt];
\fill (v60) circle[radius=.77pt];
\fill (v61) circle[radius=.77pt];
\fill (v62) circle[radius=.77pt];
\fill (v63) circle[radius=.77pt];
\fill (v64) circle[radius=.77pt];
\fill (v65) circle[radius=.77pt];
\fill (v66) circle[radius=.77pt];
\fill (v67) circle[radius=.77pt];
\fill (v68) circle[radius=.77pt];
\fill (v69) circle[radius=.77pt];
\fill (v70) circle[radius=.77pt];
\fill (v71) circle[radius=.77pt];
\fill (v72) circle[radius=.77pt];
\fill (v73) circle[radius=.77pt];
\fill (v74) circle[radius=.77pt];
\fill (v75) circle[radius=.77pt];
\fill (v76) circle[radius=.77pt];
\fill (v77) circle[radius=.77pt];
\fill (v78) circle[radius=.77pt];
\fill (v79) circle[radius=.77pt];
\fill (v80) circle[radius=.77pt];
\fill (v81) circle[radius=.77pt];
\fill (v82) circle[radius=.77pt];
\fill (v83) circle[radius=.77pt];
\fill (v84) circle[radius=.77pt];
\fill (v85) circle[radius=.77pt];
\fill (v86) circle[radius=.77pt];
\fill (v87) circle[radius=.77pt];
\fill (v88) circle[radius=.77pt];
\fill (v89) circle[radius=.77pt];
\end{tikzpicture}

%% file: sections/10-further-directions.tex
\section{Further directions}\label{sec:further}
We expect that the argument of Section~\ref{sec:sphere} can be adapted
to prove the existence of exchange polytopes for finite type LP algebras
of all ranks. The final appeal to Steinitz's theorem would need to be
replaced, since a triangulated sphere of dimension at least three need
not be the boundary complex of a convex polytope.

Fix a seed of a finite type LP algebra of rank four. Freezing any one
of its four variables gives a finite pattern of rank three
\cite[Proposition~3.7]{lam2012laurent}. Which quadruples of exchange
polytopes from Appendix~\ref{sec:catalogue} can arise in this way?

For any $P$ in the catalogue, we can realise the prism over $P$ by
adjoining $(w,t)$ to a seed for $P$ over $A$ and extending scalars
to $A[t]$. The new mutation $w\leftrightarrow t/w$ commutes with the
other three, doubling the cluster count to $180$ for $P=\mathrm{S245}$.

Is there a uniform bound on the number of clusters of a finite type
LP algebra of rank four? In Proposition~\ref{prop:fibre}, we use
$\chi(S^2)=2$ to determine the number $m$ of labelled clusters above
each decorated state. In rank four, $\chi(S^3)=0$, so $m$ would cancel
from the analogous equation, leaving the number of clusters undetermined.

%% file: sections/a-computation.tex
\section{Computational verification in SageMath}\label{sec:computation}
The \href{https://github.com/oliverdaisey/RankThreeLPAClassification}{repository}~\cite{rankthreecode}
contains the SageMath programs, the input data, and instructions
for reproducing the main calculations in this paper.

\paragraph{The upper bound on number of clusters.}
Using the bounds of Section~\ref{sec:polygons}, the first calculation
enumerates the possible states and mutations without using any examples.
It verifies that the cycle test leaves $68\,332$ decorated states, each
with a unique successor in each direction (Proposition~\ref{prop:det}).
Of the $567$ components, $559$ are positive. Applying
\eqref{eq:size} to these components gives a maximum of $90$ clusters
(Proposition~\ref{prop:upper}).

\paragraph{Realisations.}
The second calculation starts from the $567$ seeds of Section~\ref{sec:realisation}.
Independently of the enumeration, it checks the irreducibility
certificates (Lemma~\ref{lem:line}) and verifies closure under mutation
(Lemma~\ref{lem:closure}). The all-strong examples realise all $559$
positive components, with the predicted multiplicity for each decorated
state. Comparing incidence graphs verifies the counts in
Proposition~\ref{prop:witness}. We also check the three constant
triples in Section~\ref{sec:boundary} by direct mutation in SageMath.

\paragraph{The catalogue.}
For each type in Appendix~\ref{sec:catalogue}, the repository gives a
seed, the vertex--facet incidences, and rational coordinates for the
vertices. We verify in SageMath that the convex hull of these points
has the same vertex--facet incidence graph as the polytope obtained
by mutation.
The labels distinguish the $245$ all-strong types
($\mathrm{S001}$--$\mathrm{S245}$), the six types of
Proposition~\ref{prop:weak} ($\mathrm{B001}$--$\mathrm{B006}$), and the
three additional types requiring constant exchange polynomials
($\mathrm{U001}$--$\mathrm{U003}$).

%% file: sections/b-catalogue.tex
\section{The 254 exchange polytopes}\label{sec:catalogue}
\begingroup
\definecolor{graphink}{HTML}{183348}
\definecolor{tri}{HTML}{BD7058}
\definecolor{pent}{HTML}{70A7AC}
\definecolor{hex}{HTML}{DBE8EF}
\definecolor{oct}{HTML}{EFC482}
\newcommand{\facekey}[3]{%
  \tikz[baseline=-2.6pt]{%
    \filldraw[draw=graphink,fill=#2,line width=.45pt,line join=round]
    ({90-180*(1-mod(#1,2))/#1}:4.7pt)
    \foreach \j in {2,...,#1} {-- ({90-180*(1-mod(#1,2))/#1+360*(\j-1)/#1}:4.7pt)}
    -- cycle;}~#3}
\newcommand{\legendrow}{%
  \hbox to\hsize{\footnotesize\textbf{Bounded faces}\hfill
    \facekey{3}{tri}{Triangles}\hfill
    \facekey{4}{white}{Quadrilaterals}\hfill
    \facekey{5}{pent}{Pentagons}\hfill
    \facekey{6}{hex}{Hexagons}\hfill
    \facekey{8}{oct}{Octagons}}}
\newcommand{\nextplate}[1]{\vfil\clearpage
  \hbox to\hsize{\small\itshape Exchange polytopes\hfil #1 clusters}}
\newcommand{\groupgap}{\vskip6pt plus2fill}
\newcommand{\polygroup}[1]{%
  \hbox to\hsize{\color{graphink!42}\footnotesize
    \leaders\hrule height2.8pt depth-2.4pt\hfill
    \kern5pt{\color{black}\textbf{#1 clusters}}\kern5pt
    \leaders\hrule height2.8pt depth-2.4pt\hfill}%
  \vskip4pt}
\newcommand{\poly}[2]{\hfil
  \href{https://oliverdaisey.github.io/code/?polytope=#2\#lp-polytopes}{%
    \vbox{\hbox{\includegraphics[page=#1,width=\graphsize]{figures/catalogue-graphs.pdf}}%
      \vskip1pt\hbox to\graphsize{\hfil\scriptsize$\mathrm{#2}$\hfil}}}%
  \hfil}
\newcommand{\polyrow}[2]{%
  \hbox to\hsize{\def\graphsize{#1pt}\ignorespaces#2}}
\newcommand{\rowgap}{\vskip3pt plus1fill}
\newcommand{\partrow}[2]{\vtop{\hsize=#1\linewidth#2}}
\noindent\small
Each diagram links to its entry in the interactive catalogue.
The unbounded face of each exchange graph represents one facet.
\par
\setlength{\parskip}{0pt}
\offinterlineskip
\vskip9pt
\legendrow
\groupgap
\hbox to\hsize{%
  \partrow{0.2700}{\polygroup{4}%
    \polyrow{54}{\poly{1}{U001}}}\hfil%
  \partrow{0.2700}{\polygroup{6}%
    \polyrow{54}{\poly{2}{U002}}}\hfil%
  \partrow{0.4300}{\polygroup{8}%
    \polyrow{54}{\poly{3}{B001}\poly{4}{U003}}}%
}
\groupgap
\polygroup{10}
\polyrow{54}{\poly{5}{B002}\poly{6}{B004}\poly{7}{S001}\poly{8}{S002}}
\groupgap
\polygroup{12}
\polyrow{54}{\poly{9}{B005}\poly{10}{S003}\poly{11}{S004}\poly{12}{S005}%
  \poly{13}{S006}}
\groupgap
\polygroup{14}
\polyrow{54}{\poly{14}{B003}\poly{15}{S007}\poly{16}{S008}\poly{17}{S009}}
\rowgap
\polyrow{54}{\poly{18}{S010}\poly{19}{S011}\poly{20}{S012}\poly{21}{S013}}
\groupgap
\polygroup{16}
\polyrow{54}{\poly{22}{B006}\poly{23}{S014}\poly{24}{S015}\poly{25}{S016}%
  \poly{26}{S017}}
\rowgap
\polyrow{54}{\poly{27}{S018}\poly{28}{S019}\poly{29}{S020}\poly{30}{S021}}

\nextplate{18--22}
\groupgap
\polygroup{18}
\polyrow{68}{\poly{31}{S022}\poly{32}{S023}\poly{33}{S024}\poly{34}{S025}%
  \poly{35}{S026}\poly{36}{S027}}
\rowgap
\polyrow{68}{\poly{37}{S028}\poly{38}{S029}\poly{39}{S030}\poly{40}{S031}%
  \poly{41}{S032}\poly{42}{S033}}
\groupgap
\polygroup{20}
\polyrow{61}{\poly{43}{S034}\poly{44}{S035}\poly{45}{S036}\poly{46}{S037}%
  \poly{47}{S038}\poly{48}{S039}\poly{49}{S040}}
\rowgap
\polyrow{61}{\poly{50}{S041}\poly{51}{S042}\poly{52}{S043}\poly{53}{S044}%
  \poly{54}{S045}\poly{55}{S046}}
\groupgap
\polygroup{22}
\polyrow{68}{\poly{56}{S047}\poly{57}{S048}\poly{58}{S049}\poly{59}{S050}%
  \poly{60}{S051}\poly{61}{S052}}
\rowgap
\polyrow{68}{\poly{62}{S053}\poly{63}{S054}\poly{64}{S055}\poly{65}{S056}%
  \poly{66}{S057}\poly{67}{S058}}

\nextplate{24--26}
\groupgap
\polygroup{24}
\polyrow{61}{\poly{68}{S059}\poly{69}{S060}\poly{70}{S061}\poly{71}{S062}%
  \poly{72}{S063}\poly{73}{S064}\poly{74}{S065}}
\rowgap
\polyrow{61}{\poly{75}{S066}\poly{76}{S067}\poly{77}{S068}\poly{78}{S069}%
  \poly{79}{S070}\poly{80}{S071}}
\rowgap
\polyrow{61}{\poly{81}{S072}\poly{82}{S073}\poly{83}{S074}\poly{84}{S075}%
  \poly{85}{S076}\poly{86}{S077}}
\groupgap
\polygroup{26}
\polyrow{69}{\poly{87}{S078}\poly{88}{S079}\poly{89}{S080}\poly{90}{S081}%
  \poly{91}{S082}\poly{92}{S083}}
\rowgap
\polyrow{69}{\poly{93}{S084}\poly{94}{S085}\poly{95}{S086}\poly{96}{S087}%
  \poly{97}{S088}}
\rowgap
\polyrow{69}{\poly{98}{S089}\poly{99}{S090}\poly{100}{S091}\poly{101}{S092}%
  \poly{102}{S093}}

\nextplate{28--32}
\groupgap
\polygroup{28}
\polyrow{64}{\poly{103}{S094}\poly{104}{S095}\poly{105}{S096}\poly{106}{S097}%
  \poly{107}{S098}\poly{108}{S099}}
\rowgap
\polyrow{64}{\poly{109}{S100}\poly{110}{S101}\poly{111}{S102}\poly{112}{S103}%
  \poly{113}{S104}\poly{114}{S105}}
\groupgap
\polygroup{30}
\polyrow{64}{\poly{115}{S106}\poly{116}{S107}\poly{117}{S108}\poly{118}{S109}%
  \poly{119}{S110}\poly{120}{S111}}
\rowgap
\polyrow{64}{\poly{121}{S112}\poly{122}{S113}\poly{123}{S114}\poly{124}{S115}%
  \poly{125}{S116}}
\rowgap
\polyrow{64}{\poly{126}{S117}\poly{127}{S118}\poly{128}{S119}\poly{129}{S120}%
  \poly{130}{S121}}
\groupgap
\polygroup{32}
\polyrow{60}{\poly{131}{S122}\poly{132}{S123}\poly{133}{S124}\poly{134}{S125}%
  \poly{135}{S126}\poly{136}{S127}\poly{137}{S128}}
\rowgap
\polyrow{60}{\poly{138}{S129}\poly{139}{S130}\poly{140}{S131}\poly{141}{S132}%
  \poly{142}{S133}\poly{143}{S134}\poly{144}{S135}}

\nextplate{34--40}
\groupgap
\polygroup{34}
\polyrow{60}{\poly{145}{S136}\poly{146}{S137}\poly{147}{S138}\poly{148}{S139}%
  \poly{149}{S140}\poly{150}{S141}\poly{151}{S142}}
\groupgap
\polygroup{36}
\polyrow{52}{\poly{152}{S143}\poly{153}{S144}\poly{154}{S145}\poly{155}{S146}%
  \poly{156}{S147}\poly{157}{S148}\poly{158}{S149}\poly{159}{S150}}
\rowgap
\polyrow{52}{\poly{160}{S151}\poly{161}{S152}\poly{162}{S153}\poly{163}{S154}%
  \poly{164}{S155}\poly{165}{S156}\poly{166}{S157}}
\groupgap
\polygroup{38}
\polyrow{62}{\poly{167}{S158}\poly{168}{S159}\poly{169}{S160}\poly{170}{S161}}
\rowgap
\polyrow{62}{\poly{171}{S162}\poly{172}{S163}\poly{173}{S164}\poly{174}{S165}}
\groupgap
\polygroup{40}
\polyrow{62}{\poly{175}{S166}\poly{176}{S167}\poly{177}{S168}\poly{178}{S169}%
  \poly{179}{S170}}
\rowgap
\polyrow{62}{\poly{180}{S171}\poly{181}{S172}\poly{182}{S173}\poly{183}{S174}}

\nextplate{42--50}
\groupgap
\polygroup{42}
\polyrow{62}{\poly{184}{S175}\poly{185}{S176}\poly{186}{S177}\poly{187}{S178}%
  \poly{188}{S179}\poly{189}{S180}}
\rowgap
\polyrow{62}{\poly{190}{S181}\poly{191}{S182}\poly{192}{S183}\poly{193}{S184}%
  \poly{194}{S185}}
\groupgap
\polygroup{44}
\polyrow{62}{\poly{195}{S186}\poly{196}{S187}\poly{197}{S188}\poly{198}{S189}}
\rowgap
\polyrow{62}{\poly{199}{S190}\poly{200}{S191}\poly{201}{S192}\poly{202}{S193}}
\groupgap
\polygroup{46}
\polyrow{59}{\poly{203}{S194}\poly{204}{S195}\poly{205}{S196}\poly{206}{S197}%
  \poly{207}{S198}\poly{208}{S199}\poly{209}{S200}}
\groupgap
\polygroup{48}
\polyrow{59}{\poly{210}{S201}\poly{211}{S202}\poly{212}{S203}\poly{213}{S204}%
  \poly{214}{S205}\poly{215}{S206}\poly{216}{S207}}
\groupgap
\polygroup{50}
\polyrow{62}{\poly{217}{S208}\poly{218}{S209}\poly{219}{S210}\poly{220}{S211}%
  \poly{221}{S212}\poly{222}{S213}}

\nextplate{52--90}
\groupgap
\polygroup{52}
\polyrow{56}{\poly{223}{S214}\poly{224}{S215}\poly{225}{S216}\poly{226}{S217}%
  \poly{227}{S218}\poly{228}{S219}}
\groupgap
\polygroup{54}
\polyrow{56}{\poly{229}{S220}\poly{230}{S221}\poly{231}{S222}\poly{232}{S223}%
  \poly{233}{S224}\poly{234}{S225}}
\groupgap
\hbox to\hsize{%
  \partrow{0.3880}{\polygroup{56}%
    \polyrow{56}{\poly{235}{S226}\poly{236}{S227}}}\hfil%
  \partrow{0.5820}{\polygroup{60}%
    \polyrow{56}{\poly{237}{S228}\poly{238}{S229}\poly{239}{S230}}}%
}
\groupgap
\hbox to\hsize{%
  \partrow{0.4850}{\polygroup{62}%
    \polyrow{56}{\poly{240}{S231}\poly{241}{S232}}}\hfil%
  \partrow{0.4850}{\polygroup{64}%
    \polyrow{56}{\poly{242}{S233}\poly{243}{S234}}}%
}
\groupgap
\hbox to\hsize{%
  \partrow{0.5820}{\polygroup{68}%
    \polyrow{56}{\poly{244}{S235}\poly{245}{S236}\poly{246}{S237}}}\hfil%
  \partrow{0.3880}{\polygroup{70}%
    \polyrow{56}{\poly{247}{S238}\poly{248}{S239}}}%
}
\groupgap
\polygroup{72}
\polyrow{57}{\poly{249}{S240}\poly{250}{S241}\poly{251}{S242}\poly{252}{S243}}
\groupgap
\hbox to\hsize{%
  \partrow{0.4850}{\polygroup{86}%
    \polyrow{75}{\poly{253}{S244}}}\hfil%
  \partrow{0.4850}{\polygroup{90}%
    \polyrow{75}{\poly{254}{S245}}}%
}
\vfil\clearpage
\endgroup